\documentclass[12pt,a4paper]{amsart}
\usepackage[T1]{fontenc}
\usepackage[utf8]{inputenc}
\usepackage[english]{babel}
\usepackage{lmodern,mathtools,amssymb,mathrsfs}
\usepackage[expansion=false]{microtype}
\usepackage[margin=30mm]{geometry}
\usepackage{xcolor}
\usepackage{tikz}
\usepackage{needspace}
\usepackage[colorlinks=true,urlcolor=green!45!black,citecolor=red,linkcolor=blue,
 pagebackref,pdfpagelabels,bookmarksnumbered,bookmarksopen]{hyperref}
\renewcommand*{\backref}[1]{}
\renewcommand*{\backrefalt}[4]{\ifnum#1>0\space\textup{(#2)}\fi}
\usepackage{orcidlink}
\hypersetup{pdftitle={A local version of Lindqvist's conjecture},pdfauthor={Marco Squassina}}
\newcommand{\mainproof}[2][2]{%
  \par\Needspace{5\baselineskip}\addvspace{1.1\baselineskip}%
  \pdfbookmark[#1]{Proof of Theorem \getrefnumber{#2}}{proof.#2}%
  \noindent\textbf{Proof of Theorem~\ref*{#2}}\label{startproof:#2}\par
  \nobreak\smallskip\noindent\ignorespaces}
\numberwithin{equation}{section}
\newtheorem{theorem}{Theorem}[section]
\newtheorem{proposition}[theorem]{Proposition}
\newtheorem{lemma}[theorem]{Lemma}
\newtheorem{corollary}[theorem]{Corollary}
\theoremstyle{definition}

\theoremstyle{remark}
\newtheorem{remark}[theorem]{Remark}
\newtheorem*{example}{Example}
\newcommand{\R}{\mathbb R}
\newcommand{\Om}{\Omega}
\newcommand{\ballalpha}{\mathcal{A}}
\newcommand{\dd}{\,\mathrm d}
\DeclareMathOperator{\tr}{tr}
\title[A local version of Lindqvist's conjecture]{A local version of Lindqvist's conjecture}
\author[M. Squassina]{Marco Squassina \orcidlink{0000-0003-0858-4648}}
\address{Dipartimento di Matematica e Fisica, Universit\`a Cattolica del Sacro Cuore, Via della Garzetta 48, 25133 Brescia (BS), Italy}
\email{marco.squassina@unicatt.it}
\date{}

\begin{document}
\raggedbottom
\begin{abstract}
We prove a local version of Lindqvist's conjecture for every $1<p<\infty$ and $d\ge2$. Among bounded convex domains in $\mathbb R^d$, the ball is a strict local maximizer, up to similarities, of the power-concavity exponent of the first Dirichlet eigenfunction of the $p$-Laplacian. Locality is measured in Hausdorff distance after fixing the first eigenvalue. No boundary regularity is required. For $p=2$ we obtain a sharp logarithmic estimate of order two for the distance to a ball in terms of the concavity deficit, and linear control of the eigenfunction in the interior of a critical sphere. We also prove, for the Laplacian, global optimality for centrally symmetric domains with irreducible symmetry group in dimensions three and four, and give a criterion in dimensions three through eight that requires no symmetry. The ball exponent for the Laplacian decreases strictly with dimension and has a full asymptotic expansion beginning with $8/d-56/d^2+680/d^3$.
\end{abstract}
\maketitle
\setcounter{tocdepth}{2}
\begingroup
\let\originaltocsection\tocsection
\let\originaltocsubsection\tocsubsection
\renewcommand{\tocsection}[3]{\textbf{\originaltocsection{#1}{#2}{#3}}}
\renewcommand{\tocsubsection}[3]{\hspace*{1.4em}\originaltocsubsection{#1}{#2}{#3}}
\linespread{0.94}\footnotesize
\tableofcontents
\endgroup
\clearpage

\section{Introduction}

Let $\Omega\subset\mathbb R^d$, $d\ge2$, be a bounded open convex set and consider its positive first Dirichlet eigenfunction $u$, which satisfies
\[
 -\Delta u=\lambda_1(\Omega)u\quad\text{in }\Omega,\qquad u=0\quad\text{on }\partial\Omega.
\]
The boundary condition is understood in the sense of $H^1_0(\Omega)$. By the theorem of Brascamp and Lieb~\cite{BL}, $\log u$ is concave in $\Omega$ (see also~\cite{Kawohl,Kennington,Korevaar} for classical concavity principles). A stronger question is whether a positive power of $u$ is concave and, if so, how large the power can be. We set
\begin{equation}\label{eq:alpha-def}
 \alpha(\Omega):=\sup\bigl(\{0\}\cup\{\beta>0:u^\beta\text{ is concave in }\Omega\}\bigr).
\end{equation}
The exponent is independent of the normalization of $u$ and invariant under similarities of $\Omega$. Lu and Tuerkoen~\cite{LT26} recently proved that $\alpha(\Omega)\ge c_0/(\lambda_1(\Omega)\operatorname{diam}(\Omega)^2)$ for an explicit constant $c_0>0$. For comparison, Crasta and Fragal\`a~\cite{CF26} and Qin, Sun and Wang~\cite{QSW} study the concavity of $-(-\log(\kappa u))^\beta$ for suitable $\beta>0$ and small $\kappa>0$. The exponent in~\eqref{eq:alpha-def} concerns powers of $u$ itself.

Lindqvist~\cite{L94} conjectured that the ball is a maximizer of this exponent, more generally for the first eigenfunction of the $p$-Laplacian (see also~\cite[p.~188]{L08}). In the case of the Laplacian, the question was later formulated by Salani~\cite[Section~5]{Salani17} in terms of the optimal exponent: denoting by $B_d$ the unit ball in $\mathbb R^d$, does one have
\begin{equation}\label{eq:conjecture}
 \alpha(\Omega)\le \ballalpha_d,\qquad \ballalpha_d:=\alpha(B_d),
\end{equation}
with equality only for balls?

Related rigidity results concern ellipsoids for the torsion function~\cite{HNST} and balls for capacitary potentials~\cite{Salani15}.

In the plane, Gallo and Moraschi prove that the disk is the unique maximizer up to similarities for every $p>1$ and establish qualitative Hausdorff stability for $p=2$~\cite[Theorems~1.1 and~1.2]{GMplanar}. Their comparison principle~\cite[Theorem~3.3]{GMplanar} uses the Legendre transforms of the negative logarithms of two first eigenfunctions with the same eigenvalue. This allows them to compare the eigenfunctions at points with the same logarithmic gradient. See also \cite{GMconcavity} for related results.

To the best of our knowledge, the global conjecture remains open for general convex domains in dimensions $d\ge3$. To see the difficulty in extending the planar argument, set $w=-\log u$. For the Laplacian, the equation $\Delta w=\lambda_1(\Omega)+|\nabla w|^2$ shows that at corresponding points with the same logarithmic gradient and eigenvalue, the Hessians have the same trace. In two dimensions the trace of a symmetric matrix and its action on one nonzero vector determine the matrix. In higher dimensions these data leave the trace-free part of its restriction to the orthogonal complement undetermined. We instead compare the eigenfunctions on a sphere where the radial concavity constraint is attained. For the Laplacian the spherical harmonic expansion of the eigenfunction yields a quantitative estimate. For general $p$ we use spherical harmonics only after passing to a linearized limit.

We first present the sharper results for the Laplacian. Section~\ref{p:section} proves local optimality for the full range $1<p<\infty$ (Theorem~\ref{p:local}).

\subsection{Main results}

To study local optimality in~\eqref{eq:conjecture}, we measure distances between domains with the same first eigenvalue, say one. By the scaling law $\lambda_1(t\Omega)=t^{-2}\lambda_1(\Omega)$, this amounts to replacing $\Omega$ by $\sqrt{\lambda_1(\Omega)}\,\Omega$.

Let $j_{\nu,1}$ be the first positive zero of the Bessel function $J_\nu$ of the first kind and set $j_d=j_{d/2-1,1}$ (see~\cite[Sections~10.2 and 10.21]{DLMF}). Since $\lambda_1(B_d)=j_d^2$, the balls of first eigenvalue one have radius $j_d$. For nonempty compact sets $K,L\subset\mathbb R^d$, we denote by $d_H$ the Hausdorff distance given by
\[
 d_H(K,L)=\max\left\{\sup_{x\in K}\operatorname{dist}(x,L),\sup_{y\in L}\operatorname{dist}(y,K)\right\}.
\]
We define
\[
 \rho(\Omega):=\inf_{c\in\mathbb R^d}d_H\bigl(\sqrt{\lambda_1(\Omega)}\,\overline\Omega,\overline{B(c,j_d)}\bigr),
\]
where $B(c,r)$ denotes the ball of center $c$ and radius $r$. Like $\alpha$, the distance $\rho$ is invariant under similarities. The infimum over $c$ is attained since the distance tends to infinity as $|c|\to\infty$; hence $\rho(\Omega)=0$ precisely for balls, since an open convex set is the interior of its closure.

For the comparison of eigenfunctions, normalize $\lambda_1(\Omega)=1$, put the maximum at zero and set $u(0)=1$. Denote by $U$ the corresponding radial eigenfunction on $B(0,j_d)$ with $U(0)=1$. The \emph{critical radius} $R_d$ is the unique $r\in(0,j_d)$ at which $(U^{\ballalpha_d})''(r)=0$ (Proposition~\ref{prop:unique-min}).

\begin{theorem}[Local optimality and sharp stability]\label{thm:hausdorff}
For $d\ge2$ there exist $c_d,C_d,\allowbreak\delta_d>0$ such that every bounded open convex domain $\Omega\subset\R^d$ with $0<\rho(\Omega)<\delta_d$ satisfies
\begin{equation}\label{eq:hausdorff-modulus}
 \ballalpha_d-\alpha(\Omega)\ge c_d\exp\left(-\frac{C_d}{\sqrt{\rho(\Omega)}}\right).
\end{equation}
In particular, $\alpha(\Omega)\le\ballalpha_d$ locally, with equality only for balls. The power $1/2$ of $\rho(\Omega)$ in the denominator cannot be decreased, even among analytic uniformly convex domains.

Under the above normalization, $\overline{B(0,R_d)}\subset\Omega$ after decreasing $\delta_d$ if necessary. For each $0<t<R_d$ and integer $m\ge0$,
\begin{equation}\label{eq:linear-interior}
 \|u-U\|_{C^m(\overline{B(0,t)})}
 \le C_{d,m,t}\big(\ballalpha_d-\alpha(\Omega)\big).
\end{equation}
\end{theorem}

Our second result gives a comparison without any smallness assumption on $\rho$. A group $G\subset O(d)$ acts irreducibly if its only invariant linear subspaces are $\{0\}$ and $\mathbb R^d$.

\begin{theorem}[Global comparison and rigidity]\label{thm:symmetric-global}
Let $3\le d\le8$ and let $\Omega\subset\R^d$ be a bounded open convex domain. Normalize $\lambda_1(\Omega)=1$ and $u(0)=\max u=1$. Put
\[
 m_d=2\ (d=3),\qquad m_d=3\ (d=4,5),\qquad
 m_d=4\ (d=6,7,8).
\]
Suppose that
\begin{equation}\label{eq:center-conditions}
 \operatorname{dist}(0,\partial\Omega)\ge R_d,\qquad
 D^i u(0)=D^i U(0)\quad(2\le i\le m_d).
\end{equation}
Here $D^i$ denotes the full derivative of order $i$. In dimension three the only derivative condition is $D^2u(0)=-I/3$, where $I$ is the identity matrix. In dimensions four and five we require $D^2u(0)=-I/d$ and $D^3u(0)=0$. Then
\[
 \alpha(\Omega)\le \ballalpha_d,
\]
with equality if and only if $\Omega$ is a ball. For some $\gamma_d>0$, estimate~\eqref{eq:hausdorff-modulus} holds with constants depending only on $d$ whenever $0<\ballalpha_d-\alpha(\Omega)<\gamma_d$.

For the following symmetry statements let $3\le d\le5$. Suppose $\Omega=-\Omega$ and $g\Omega=\Omega$ for every $g$ in an irreducible subgroup $G\subset O(d)$. In dimensions three and four these symmetries imply all of~\eqref{eq:center-conditions}. In dimension five they suffice together with $\operatorname{dist}(0,\partial\Omega)\ge R_5$.

For these centrally symmetric classes there exist $\eta_d,c_d,C_d>0$ with the following property. Let $\Omega_0$ have the above symmetries about zero and $\lambda_1(\Omega_0)=1$, with the additional radius condition in dimension five. If a bounded open convex domain $\Omega$ with $\lambda_1(\Omega)=1$ satisfies $d_H(\overline\Omega,\overline{\Omega_0})<\eta_d$ up to translations, then, provided $\Omega$ is not a ball, $\alpha(\Omega)<\ballalpha_d$ and~\eqref{eq:hausdorff-modulus} holds with constants $c_d,C_d$. No symmetry is required of $\Omega$.
\end{theorem}

\noindent
In dimension three, invariance under an irreducible group alone gives the derivative condition. Without central symmetry the radius condition must still be checked. For a test independent of the eigenvalue, let $x_0$ maximize the eigenfunction and put
\[
 r_-=\operatorname{dist}(x_0,\partial\Omega),\qquad
 r_+=\max_{x\in\overline\Omega}|x-x_0|.
\]
Domain monotonicity gives $r_+\sqrt{\lambda_1(\Omega)}\ge j_d$. Hence
\begin{equation}\label{eq:radius-ratio}
 \frac{r_-}{r_+}\ge\frac{R_d}{j_d}
 \quad\Longrightarrow\quad r_-\sqrt{\lambda_1(\Omega)}\ge R_d.
\end{equation}
Lemma~\ref{lem:spectral-low-d} gives explicit sufficient ratios. This test concerns only the radius in~\eqref{eq:center-conditions}.

\begin{figure}[htbp]
\centering
\begin{tikzpicture}[line join=round,line cap=round,font=\small]
\definecolor{edge}{RGB}{30,57,79}
\definecolor{face}{RGB}{75,140,164}
\definecolor{vertex}{RGB}{160,58,18}
\tikzset{solidface/.style={draw=edge,line width=.65pt},
hiddenedge/.style={draw=edge!65,densely dashed,line width=.45pt}}
\begin{scope}[xshift=-32mm,scale=1.05]
\coordinate (A) at (.2,.166);
\coordinate (B) at (-1.4,.766);
\coordinate (C) at (-.2,1.566);
\coordinate (D) at (1.4,.966);
\coordinate (E) at (.2,-1.566);
\coordinate (F) at (-1.4,-.966);
\coordinate (G) at (-.2,-.166);
\coordinate (H) at (1.4,-.766);
\draw[solidface,fill=face!12] (A)--(B)--(C)--(D)--cycle;
\draw[solidface,fill=face!28] (A)--(B)--(F)--(E)--cycle;
\draw[solidface,fill=face!52] (A)--(D)--(H)--(E)--cycle;
\draw[hiddenedge] (C)--(G)--(F) (G)--(H);
\fill[vertex] (D) circle (1.5pt) node[right=2pt,text=black] {$v$};
\fill[vertex] (F) circle (1.5pt) node[left=2pt,text=black] {$-v$};
\end{scope}
\begin{scope}[xshift=32mm,scale=1.64]
\coordinate (A) at (.94,-.117);
\coordinate (B) at (-.342,-.321);
\coordinate (C) at (-.94,.117);
\coordinate (D) at (.342,.321);
\coordinate (T) at (0,.94);
\coordinate (S) at (0,-.94);
\draw[solidface,fill=face!12] (C)--(T)--(B)--cycle;
\draw[solidface,fill=face!28] (B)--(T)--(A)--cycle;
\draw[solidface,fill=face!39] (C)--(B)--(S)--cycle;
\draw[solidface,fill=face!58] (B)--(A)--(S)--cycle;
\draw[hiddenedge] (C)--(D)--(A) (T)--(D)--(S);
\fill[vertex] (T) circle (1pt) node[right=2pt,text=black] {$v$};
\fill[vertex] (S) circle (1pt) node[left=2pt,text=black] {$-v$};
\end{scope}
\node at (-3.2,-2.05) {(a) Cube, $\|x\|_\infty<1$};
\node at (3.2,-2.05) {(b) Regular octahedron, $\|x\|_1<1$};
\end{tikzpicture}
\caption{Two domains in $\R^3$ covered by Theorem~\ref{thm:symmetric-global}.
In each case the marked vertices realize the diameter and $\rho(\Omega)\ge\pi/2$.}
\label{fig:polyhedra}
\end{figure}
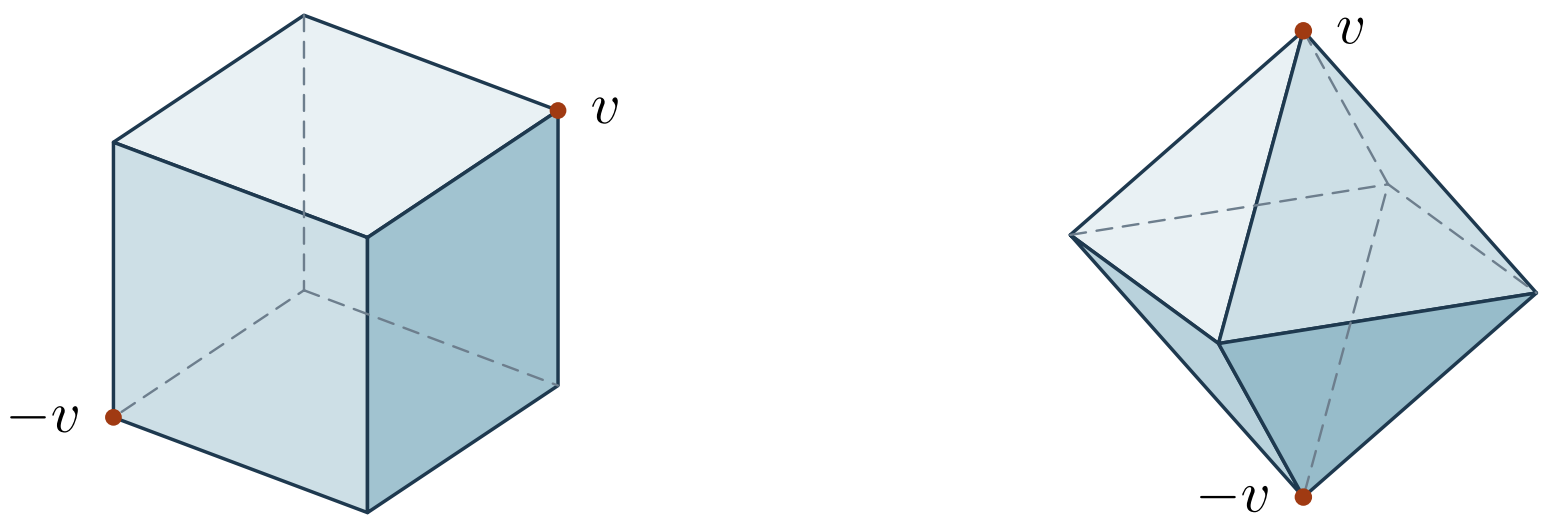

\begin{example}
In dimensions three and four Theorem~\ref{thm:symmetric-global} applies to all $\ell^s$ unit balls, $1\le s\le\infty$, as well as to the domains
\[
 \Omega_f=\left\{x\in\mathbb R^d:\sum_{i=1}^d f(x_i)<1\right\},
\]
where $f:\mathbb R\to\mathbb R$ is even, convex and coercive, with $f(0)=0$. In dimension three it also applies to the interiors of the cube and the regular octahedron (Figure~\ref{fig:polyhedra}), as well as the regular dodecahedron and icosahedron. In dimension five the result applies to all $\ell^s$ unit balls with $1\le s\le2$, including the cross-polytope. In dimension eight the comparison applies to $W(E_8)$-invariant domains with $r_-/r_+\ge0.785$. We verify these assertions at the end of Section~\ref{sec:symmetric-proof}.
\end{example}

The power $1/2$ in the exponential estimate of Theorem~\ref{thm:symmetric-global} remains optimal even if we restrict to analytic uniformly convex domains invariant under signed permutations (see Section~\ref{sec:sharpness}).

Since the ball provides the reference exponent in Lindqvist's conjecture, it is natural to study its dependence on the dimension.

\begin{theorem}[Asymptotics and monotonicity of the ball exponent]\label{thm:dimension-main}
For every $d\ge2$ we have $\ballalpha_d>8/(d+7)$ and $\ballalpha_{d+1}<\ballalpha_d$. As $d\to\infty$, the ball exponent admits an asymptotic expansion to every order in $d^{-1}$, beginning with
\[
 \ballalpha_d=\frac8d-\frac{56}{d^2}+\frac{680}{d^3}+O(d^{-4}).
\]
\end{theorem}

The ball exponent is close to one in the plane (indeed, $8/9<\ballalpha_2<1$); it decreases strictly with the dimension and tends to zero, illustrating the marked deterioration of power concavity for balls in higher dimensions.

Lindqvist~\cite{L94,L08} proved that $\ballalpha_d>1/d$ (see also~\cite[p.~41]{GMSlog}, where a stronger lower bound in dimension two is recalled). For Euclidean balls, the estimate of Ishige, Salani and Takatsu~\cite[Appendix~A]{IST22} gives $\ballalpha_d\ge(d-1)/j_d^2$. Our lower bound $8/(d+7)$ exceeds this last bound for every $d\ge2$ and improves the more precise explicit bound of Lindqvist for $d\ge5$; moreover, $\ballalpha_d-8/(d+7)\sim288/d^3$ as $d\to\infty$. We refer to Remark~\ref{rem:lindqvist-comparison} for the detailed comparison.

\smallskip
\noindent\textit{Local optimality for the $p$-Laplacian.}
For $1<p<\infty$, let $\lambda_{1,p}(\Omega)$ be the first Dirichlet eigenvalue of the $p$-Laplacian and define $\alpha_p(\Omega)$ by~\eqref{eq:alpha-def} using the corresponding positive eigenfunction. Put $j_{d,p}=\lambda_{1,p}(B_d)^{1/p}$ and
\[
 \rho_p(\Omega)=\inf_{c\in\mathbb R^d}
 d_H\bigl(\lambda_{1,p}(\Omega)^{1/p}\overline\Omega,
          \overline{B(c,j_{d,p})}\bigr).
\]
Thus $\alpha_2=\alpha$ and $\rho_2=\rho$. Theorem~\ref{p:local} asserts that for every fixed $d\ge2$ and $1<p<\infty$ there exists $\varepsilon_{d,p}>0$ such that
\[
 0<\rho_p(\Omega)<\varepsilon_{d,p}
 \quad\Longrightarrow\quad
 \alpha_p(\Omega)<\alpha_p(B_d).
\]
The sharp stability estimate~\eqref{eq:hausdorff-modulus} and the interior estimate~\eqref{eq:linear-interior} concern $p=2$.

\subsection{Idea of the proofs}
For the Laplacian, normalize both first eigenvalues to one and place the maxima of the two eigenfunctions at the origin, with value one. Write $U$ for the radial eigenfunction of the ball and $a=\ballalpha_d$. The key observation is that $(U^a)''$ vanishes at exactly one radius $R$ in the ball. On this \emph{critical sphere} the radial concavity inequality for the ball is an equality. Testing the same inequality for $u$ there detects how far the trace of $u/U$ is from the constant one.

For Theorem~\ref{thm:hausdorff}, the Helmholtz equation determines the radial derivative of the quotient from its trace. The resulting linear operator is coercive on spherical harmonics of degree at least two. Normalization and centering fix the other modes. A quadratic term has the wrong sign, so we integrate only where the linear operator applied to the trace is positive. Near the ball the small oscillation of the trace allows us to absorb this term and bound the squared $L^2$ trace error by the concavity deficit. The same argument controls the $L^1$ norm of the linear operator applied to the trace. Inward decay of the modes then gives the linear estimate~\eqref{eq:linear-interior}.

The argument in Section~\ref{sec:convergence} explains the square root in~\eqref{eq:hausdorff-modulus}. A Hausdorff displacement $h$ from the ball centered at the maximum is visible, by convexity, on an angular cap of radius comparable to $\sqrt h$. Spherical harmonics up to degree of order $h^{-1/2}$ suffice to resolve this cap. Their attenuation towards the critical sphere leads to a deficit of at least $c\exp(-C/\sqrt h)$. Conversely, perturbations of degree $\ell$ can move the boundary by order $\ell^{-2}$ while remaining exponentially small in the interior. Controlling concavity also in the boundary layer proves sharpness.

For Theorem~\ref{thm:symmetric-global}, the derivative conditions remove the modes of degrees two through $m_d$. All higher modes have positive coefficients in the integrated concavity inequality at the critical radius. We approach this radius from below so that the sphere may touch the boundary. Central symmetry and irreducibility supply both the derivative and radius conditions in dimensions three and four.

In Section~\ref{sec:dimension-proof}, we prove Theorem~\ref{thm:dimension-main} by taking the inverse square of the radial logarithmic derivative as the independent variable. This puts the profiles in different dimensions on a common interval. A comparison argument yields monotonicity. The rescaled Riccati equation determines successive corrections to the profile near its minimum. Nondegeneracy then allows us to expand the minimizing point as well as the minimum.

For Theorem~\ref{p:local} we choose the center by cancelling the translation modes of the logarithmic trace. The equation may be singular or degenerate at the maximum. A nonlinear flux identity controls the energy across that point, so we can linearize on annuli and retain a finite-energy condition at the center. A variational comparison with the translation mode excludes every higher harmonic in the limiting trace. A Rellich identity then rules out concentration of the normal derivatives on the critical sphere.

\section{The radial profile and the critical radius}\label{sec:radial-prelim}\label{sec:ball-general}
Throughout, $\Omega$ is bounded, open and convex, $d\ge2$, and $\lambda=\lambda_1(\Omega)$, unless otherwise specified. We write $\mathbb S^{d-1}=\partial B_d$, $I$ for the identity matrix and $t_+=\max\{t,0\}$. The symbols $c,C$ denote positive constants which may change between occurrences. Their dependence on parameters other than the fixed dimension is indicated where relevant. We write $X\asymp Y$ if $cY\le X\le CY$. For a compact convex set $K$ we use the support function $h_K(\theta)=\sup_{x\in K}x\cdot\theta$ on $\mathbb S^{d-1}$, writing $h_\Omega=h_{\overline\Omega}$. For compact convex sets the identity $d_H(K,L)=\|h_K-h_L\|_\infty$ follows from the fact that, for $t\ge0$, the inclusion $K\subset L+t\overline{B_d}$ is equivalent by separation to $h_K\le h_L+t$.

\subsection{Characterization of the ball exponent}
Fix $d\ge2$ and let $B=B_d$ be the unit ball in $\R^d$. We suppress the dimension index on radial quantities whenever the dimension is fixed. Set
\[
 \zeta=\frac d2-1,\qquad j=j_{\zeta,1},\qquad
 \phi(r)=r^{-\zeta}J_\zeta(jr),\qquad \lambda=j^2.
\]
The value at zero is understood by continuous extension. The function $\phi$ is positive on $[0,1)$, solves
\[
 \phi''+\frac{d-1}{r}\phi'+\lambda\phi=0,\qquad \phi'(0)=\phi(1)=0,
\]
and is a first Dirichlet eigenfunction of $B$. Integrating the radial equation gives $r^{d-1}\phi'(r)=-\lambda\int_0^r t^{d-1}\phi(t)\dd t$, hence $\phi'<0$ on $(0,1]$. To study the concavity of $\phi^\alpha$, set
\[
 \widehat{q}=-\frac{\phi'}\phi,\qquad F_d=\frac{\widehat{q}'}{\widehat{q}^2},\qquad \beta_*=-\phi'(1)>0.
\]
Indeed, $(\phi^\alpha)''=\alpha\phi^\alpha(\alpha \widehat{q}^2-\widehat{q}')$ for $\alpha>0$, so radial concavity is equivalent to $\alpha\le F_d$ on $(0,1)$. The radial equation gives
\begin{equation}\label{nd:eq:q-ode}
 \widehat{q}'=\widehat{q}^2-\frac{d-1}{r}\widehat{q}+\lambda.
\end{equation}
Also $\widehat{q}'=(-\log\phi)''>0$ by the improved log-concavity estimate of Andrews and Clutterbuck~\cite[Theorem~1.5]{AC11}.

\begin{lemma}\label{nd:lem:ball}
One has
\[
0<\ballalpha_d=\min_{0<r<1}F_d(r)<1.
\]
Any minimizing radius $r_*$ belongs to $(0,1)$ and satisfies (stars denote evaluation at $r_*$)
\begin{align}
\widehat{q}_*\widehat{q}_*''&=2(\widehat{q}_*')^2,\label{nd:eq:critical}\\
\left(\frac{d-1}{r_*}-2\widehat{q}_*+\frac{2\widehat{q}_*'}{\widehat{q}_*}\right)\widehat{q}_*'
&=\frac{d-1}{r_*^2}\widehat{q}_*.
\label{nd:eq:critical-factor}
\end{align}
\end{lemma}
\begin{proof}
The tangential eigenvalues of $D^2(\phi^\alpha)$ are $(\phi^\alpha)'/r<0$ (with multiplicity $d-1$), and at the origin the Hessian is a negative scalar multiple of the identity for every $\alpha>0$. Thus $\ballalpha_d=\inf_{0<r<1}F_d(r)$.

Expanding \eqref{nd:eq:q-ode} near the origin (recall that $\widehat{q}$ is odd and analytic there), we obtain
\[
\widehat{q}(r)=\frac\lambda d r+\frac{\lambda^2}{d^2(d+2)}r^3+O(r^5),
\qquad
F_d(r)=\frac d{\lambda r^2}+\frac1{d+2}+O(r^2).
\]
At the other endpoint, put $t=1-r$. The equation for $\phi$ gives $\phi''(1)=(d-1)\beta_*$, and hence
\begin{align*}
\phi(1-t)&=\beta_*t+\frac{d-1}{2}\beta_*t^2+O(t^3),\\
\widehat{q}(1-t)&=t^{-1}+\frac{d-1}{2}+O(t),\\
F_d(1-t)&=1-(d-1)t+O(t^2).
\end{align*}
Thus $F_d$ diverges at zero and tends to $1$ from below at the boundary. Its infimum is attained in $(0,1)$ and is positive since $\widehat{q}'>0$.

Let $r_*$ be a minimizing radius. The condition $F_d'(r_*)=0$ gives \eqref{nd:eq:critical}, while differentiation of \eqref{nd:eq:q-ode} yields
\[
 \widehat{q}''=\left(2\widehat{q}-\frac{d-1}{r}\right)\widehat{q}'+\frac{d-1}{r^2}\widehat{q}.
\]
Substituting $\widehat{q}_*''=2(\widehat{q}_*')^2/\widehat{q}_*$ in this last identity gives \eqref{nd:eq:critical-factor}.
\end{proof}

At a minimizing radius $(\phi^{\ballalpha_d})''(r_*)=0$. In the ball of eigenvalue one, $B(0,j)$, the normalized eigenfunction $U$ satisfies $U(jr)=\phi(r)/\phi(0)$ and $-U'(jr)/U(jr)=\widehat{q}(r)/j$. The ratio of the derivative of $-U'/U$ to its square is unchanged by this scaling, so the corresponding critical radius is $R=jr_*$.

\subsection{Uniqueness of the critical radius}
To prove uniqueness of the critical radius and compare different dimensions, we seek an equation in the logarithmic gradient independent of $j$. Dividing~\eqref{nd:eq:q-ode} by $\widehat{q}^2$ gives $F_d=1+\lambda/\widehat{q}^2-(d-1)/(r\widehat{q})$, suggesting the variable $\nu=j^2/\widehat{q}^2$. Since $\widehat{q}$ increases from zero to $+\infty$ with positive derivative, $r\mapsto\nu$ is a smooth decreasing bijection from $(0,1)$ onto $(0,+\infty)$ with nonvanishing derivative. Set
\begin{equation}\label{eq:ball-model-general}
 f_d(\nu):=F_d(r),\qquad
 \mathscr P_d(\nu,F):=F(F+\nu-1)-\frac{(1+\nu-F)^2}{d-1}.
\end{equation}
The profile $f_d$ satisfies
\begin{equation}\label{eq:ball-ode-general}
 \frac{\dd f_d}{\dd\nu}=\frac{\mathscr P_d(\nu,f_d)}{2\nu f_d}.
\end{equation}
Indeed, differentiating $\nu=j^2/\widehat{q}^2$ and $F_d=1+\nu-(d-1)/(r\widehat{q})$ with respect to $r$, we find $\nu'=-2\nu \widehat{q}F_d$ and
\[
 \frac{F_d'}{\widehat{q}}=-2\nu F_d+(d-1)\left(\frac1{(r\widehat{q})^2}+\frac{F_d}{r\widehat{q}}\right).
\]
Substituting $(d-1)/(r\widehat{q})=1+\nu-F_d$ gives
\[
 \frac{F_d'}{\nu'}=\frac{2\nu F_d-F_d(1+\nu-F_d)-(1+\nu-F_d)^2/(d-1)}{2\nu F_d}
 =\frac{\mathscr P_d(\nu,F_d)}{2\nu F_d}.
\]
In eigenvalue-one coordinates, $\nu$ is just the inverse square of $-U'/U$ at radius $jr$.

From the expansions in Lemma~\ref{nd:lem:ball} we obtain
\begin{align}
f_d(\nu)&=1-\frac{d-1}{j}\sqrt\nu+O(\nu),
&&\nu\downarrow0,\notag\\
f_d(\nu)&=\frac\nu d+\frac3{d+2}+O(\nu^{-1}),
&&\nu\to\infty.\label{eq:ball-large-general}
\end{align}
Indeed, near the boundary $\sqrt\nu=jt+O(t^2)$, whereas near the origin
\[
 \nu=\frac{d^2}{\lambda r^2}-\frac{2d}{d+2}+O(r^2),
 \qquad F_d(r)=\frac d{\lambda r^2}+\frac1{d+2}+O(r^2).
\]

\begin{proposition}[Unique nondegenerate radial minimum]\label{prop:unique-min}
The profile $f_d$ has exactly one stationary point $\nu_*$. It is a nondegenerate global minimum. The same holds for $F_d$ at the corresponding radius $r_*$. Moreover,
\[
\nu_*<\frac{(d+1)\ballalpha_d-2}{2}.
\]
\end{proposition}
\begin{proof}
Write $f=f_d$. By Lemma~\ref{nd:lem:ball} and the change of variable, $f$ has an interior minimum. At any stationary point $\nu_0$, writing $F_0=f(\nu_0)$, we have $\mathscr P_d(\nu_0,F_0)=0$ and, by differentiation of~\eqref{eq:ball-ode-general},
\[
 f''(\nu_0)=\frac{\partial_\nu\mathscr P_d(\nu_0,F_0)}{2\nu_0 F_0},\qquad
 \partial_\nu\mathscr P_d(\nu,F)=\frac{(d+1)F-2(1+\nu)}{d-1}.
\]
Suppose that $f''(\nu_0)\le0$. Since $\partial_{\nu\nu}\mathscr P_d=-2/(d-1)<0$, strict concavity in $\nu$ gives $\mathscr P_d(\nu,F_0)<0$ for every $\nu>\nu_0$. The constant function $F_0>0$ is therefore a supersolution of~\eqref{eq:ball-ode-general} on $[\nu_0,+\infty)$. The right-hand side is smooth for $\nu,F>0$, so scalar ODE comparison gives $f(\nu)\le F_0$ for all $\nu\ge\nu_0$ (on each compact interval). This contradicts~\eqref{eq:ball-large-general}, by which $f(\nu)\to+\infty$.

Thus every stationary point is a nondegenerate local minimum, and there is only one: two strict local minima would require an intervening stationary point which is not a strict minimum. The change of variable has nonvanishing derivative, so the same uniqueness and nondegeneracy hold for $F_d$. Finally $f(\nu_*)=\ballalpha_d$ and $\partial_\nu\mathscr P_d(\nu_*,\ballalpha_d)>0$ give the claimed bound.
\end{proof}

When several dimensions are involved, we write $r_{*,d}$ and $\nu_{*,d}$ for the two minimizing coordinates and $R_d=j_dr_{*,d}$ for the critical radius at eigenvalue one.

The inequality for $\nu_*$ in Proposition~\ref{prop:unique-min} also yields an explicit lower bound for $\ballalpha_d$, which will be used in the proofs of Theorems~\ref{thm:symmetric-global} and~\ref{thm:dimension-main}.

\begin{corollary}\label{cor:ball-lower-bound}
For every $d\ge2$,
\[
 \ballalpha_d>\frac8{d+7}.
\]
\end{corollary}
\begin{proof}
Setting $A=\ballalpha_d$, we have $\mathscr P_d(\nu_*,A)=0$, or equivalently
\[
\nu_*^2-\bigl((d+1)A-2\bigr)\nu_*
+1+(d-3)A-(d-2)A^2=0.
\]
Completing the square gives
\begin{equation}\label{eq:dimension-discriminant}
 (d-1)A((d+7)A-8)=\big((d+1)A-2-2\nu_*\big)^2.
\end{equation}
The right-hand side of~\eqref{eq:dimension-discriminant} is strictly positive by Proposition~\ref{prop:unique-min}. Since $A>0$, we obtain the claim.
\end{proof}

\subsection{Relations between dimensions}
Let $U_n$ denote the radial first eigenfunction with $U_n(0)=1$ on the ball of radius $j_n$ in dimension $n$, with eigenvalue one, extended by its entire radial Helmholtz solution, and put $q_n=-U_n'/U_n$ on $(0,j_n)$.
The following relations will be useful because the radial factor of a spherical harmonic of degree $\ell$ in dimension $d$ is related to the profile in dimension $d+2\ell$.

\begin{lemma}[Dimension-shift identities]\label{lem:dimension-shift}
For every integer $n\ge2$,
\begin{equation}\label{eq:dimension-shift}
 U_n'=-\frac rn U_{n+2},\qquad U_n=U_{n+2}+\frac rn U_{n+2}'.
\end{equation}
Moreover, $j_{n+2}>j_n$ and $q_n(r)>q_{n+2}(r)$ for $0<r<j_n$.
\end{lemma}
\begin{proof}
Differentiating the radial equation for $U_n$ shows that $-nU_n'/r$ solves the radial equation in dimension $n+2$ and has value one at zero; uniqueness of the regular radial solution gives the first identity. Substituting it into the equation for $U_n$ gives the second. Since $U_n'<0$ on $(0,j_n]$ by integration of its equation, $U_{n+2}>0$ there and $j_{n+2}>j_n$. Moreover, taking the logarithmic derivative of $U_n/U_{n+2}=1-rq_{n+2}/n$ yields
\[
 q_n-q_{n+2}=\frac{q_{n+2}+rq_{n+2}'}{n-rq_{n+2}}>0\qquad(0<r<j_n).
\]
The denominator is positive by the quotient identity and the numerator is positive by the positivity of $q_{n+2},q_{n+2}'$ proved in Section~\ref{sec:radial-prelim} (with eigenvalue-one scaling).
\end{proof}

\section{Local optimality and quantitative stability}\label{sec:uniform-local}
\subsection{General properties of the first eigenfunction}\label{sec:general-levels}
We first recall some properties of the eigenfunction needed for the comparison and compactness arguments below. Let $u\in H^1_0(\Omega)$ be the positive first eigenfunction of $\Omega$, with $\lambda=\lambda_1(\Omega)$. Setting $w=-\log u$, we have
\[
\Delta w=|\nabla w|^2+\lambda\qquad\text{in }\Omega.
\]

We give the approximation argument for the boundary estimate, as no regularity of the domains in Theorems~\ref{thm:hausdorff} and~\ref{thm:symmetric-global} is assumed. On a smooth convex domain $D$, the gradient estimate of Della Pietra, di Blasio and Gavitone~\cite{DdBG20} for $p=2$ and the Euclidean norm gives, for its positive first eigenfunction $v$ normalized by $\max v=1$,
\[
 |\nabla v|^2\le\lambda_1(D)(1-v^2).
\]
In particular the zero extension is $\sqrt{\lambda_1(D)}$-Lipschitz. Indeed, integrate along a segment inside $D$, stopping at the first boundary point if the other endpoint is outside.

We record the limit argument for later use. Suppose that bounded open convex sets $D_i$ converge to $\Omega$ in Hausdorff distance of the closures. After translating an interior ball of $\Omega$ to the origin, the support function of $\overline\Omega$ is bounded below by a positive constant. Uniform convergence of support functions therefore gives
\[
 (1-\epsilon_i)\Omega\subset D_i\subset(1+\epsilon_i)\Omega,\qquad
 \epsilon_i\to0.
\]
Domain monotonicity and scaling yield $\lambda_1(D_i)\to\lambda$. Suppose the positive first eigenfunctions $v_i$ have maximum one and their zero extensions are $\sqrt{\lambda_1(D_i)}$-Lipschitz. Their supports lie in a fixed ball, so a subsequence converges uniformly by Arzel\`a--Ascoli. Its limit has maximum one, is $\sqrt\lambda$-Lipschitz and vanishes outside $\overline\Omega$, hence also on $\partial\Omega$. It belongs to $H^1_0(\Omega)$ by the trace theorem for bounded Lipschitz domains. Each compact subset of $\Omega$ is eventually contained in $D_i$ with a uniform interior margin. Interior elliptic estimates thus give convergence in $C^k_{\rm loc}(\Omega)$ for every $k$, after extraction, and the limit solves the eigenvalue equation with eigenvalue $\lambda$. Simplicity identifies the limit uniquely, so the entire sequence converges.

Apply this argument first to smooth strictly convex approximations of $\Omega$. Such approximations can be obtained by mollifying the squared distance to $\overline\Omega$ and adding $\epsilon |x|^2$ before taking a sublevel set at height $\sqrt\epsilon$, with mollification radius $\epsilon$. Indeed, the resulting smooth strongly convex function is $O(\epsilon)$ on $\overline\Omega$ and is bounded below by $(\operatorname{dist}(x,\overline\Omega)-\epsilon)_+^2$. The level is regular for small $\epsilon$ since it lies above the minimum. We conclude that, for $U_0=\max_\Omega u$,
\begin{equation}\label{eq:boundary-control}
 \|\nabla u\|_\infty\le\sqrt\lambda\,U_0,\qquad
 u(x)\le\sqrt\lambda\,U_0\operatorname{dist}(x,\partial\Omega).
\end{equation}
In particular the Lipschitz hypothesis in the limit argument now holds for arbitrary bounded convex $D_i$.

Every positive admissible exponent is at most one. Indeed, along a segment ending at the boundary, concavity gives a linear lower bound for $u^\alpha$, whereas the boundary estimate gives an upper bound of order $t^\alpha$, with $t$ the distance along the segment from its boundary endpoint. Admissible exponents are downward closed (see~\cite{Kennington}), and their positive supremum is admissible by continuity.

To compare different concavity exponents, it is convenient to express the concavity condition in a form affine in the exponent. For $\alpha\ge0$, set
\[
 M_\alpha(u)=(1-\alpha)\nabla u\otimes\nabla u-uD^2u.
\]
For positive $u$, direct differentiation gives
\[
 D^2(u^\alpha)=-\alpha u^{\alpha-2}M_\alpha(u),\qquad
 M_\alpha(u)=u^2(D^2w-\alpha\nabla w\otimes\nabla w).
\]
Thus $M_\alpha(u)\ge0$ is equivalent to concavity of $u^\alpha$ if $\alpha>0$, and to log-concavity of $u$ if $\alpha=0$. In particular $M_{\alpha(\Omega)}(u)\ge0$.

We use the following strict form of log-concavity.

\begin{lemma}\label{lem:strict}
The matrix $D^2w$ is positive definite at every point of $\Om$. In particular, $w$ has a unique critical point, which is its minimum (and the maximum of $u$).
\end{lemma}
\begin{proof}
Write $D=\operatorname{diam}(\Omega)$. For a unit vector $e$ and $t>0$ with $x,x+te\in\Omega$, Andrews and Clutterbuck~\cite[Theorem~1.5]{AC11}, with zero potential and interval ground state $\cos(\pi s/D)$, give
\[
 (\nabla w(x+te)-\nabla w(x))\cdot e
 \ge \frac{2\pi}{D}\tan\left(\frac{\pi t}{2D}\right).
\]
The estimate passes from smooth strictly convex approximations to $\Omega$ by the interior convergence just proved and convergence of diameters. Dividing by $t$ and letting $t\downarrow0$ yields $D^2w\ge(\pi/D)^2 I$. Since $w$ tends to infinity at the boundary, strict convexity gives the assertion.
\end{proof}

\subsection{The critical sphere and a trace inequality}\label{sec:critical-sphere}
By similarity invariance of $\alpha$ and $\rho$, we may assume that $\lambda=1$ and, after a translation, that the maximum of $u$ is attained at zero; we normalize $u(0)=1$. As in Section~\ref{sec:radial-prelim}, let $j=j_{d/2-1,1}$. We denote by $U$ the radial eigenfunction on $B(0,j)$ with $U(0)=1$, and in these coordinates we write $q=-U'/U$. By Proposition~\ref{prop:unique-min}, there is a unique radius $R=jr_*$ at which $q'/q^2=\ballalpha_d$; in particular, $(U^{\ballalpha_d})''(R)=0$. For the moment assume that $\overline{B(0,R)}\subset\Omega$.

Write $x=r\theta$ with $r=|x|>0$ and $\theta\in\mathbb S^{d-1}$. We denote the spherical gradient and Laplace--Beltrami operator by $\nabla_{\mathbb S^{d-1}}$ and $\Delta_{\mathbb S^{d-1}}$, respectively. On $B(0,j)\cap\Omega$ consider the quotient $b(r,\theta)=u(r\theta)/U(r)$, and set $b_R(\theta)=b(R,\theta)$. Since $-\Delta(Ub)=Ub$, the radial equation for $U$ yields
\[
 b_{rr}=\left(2q-\frac{d-1}{r}\right)b_r-r^{-2}\Delta_{\mathbb S^{d-1}}b.
\]
On the critical sphere, the identity $(U^{\ballalpha_d})''(R)=0$ gives $UU''-(1-\ballalpha_d)(U')^2=0$. Expanding the quadratic expression $-M_{\ballalpha_d}(u)[e_r,e_r]$ for $u=Ub$, where $e_r$ is the radial unit vector, and using the equation for $b$, we obtain, with all radial quantities evaluated at $R$,
\begin{align*}
 \frac{uu_{rr}-(1-\ballalpha_d)u_r^2}{U^2}
 &=b_R b_{rr}-2\ballalpha_d q b_R b_r-(1-\ballalpha_d)b_r^2\\
 &=b_R\left[-R^{-2}\Delta_{\mathbb S^{d-1}}b_R
 +\left(2(1-\ballalpha_d)q-\frac{d-1}{R}\right)b_r\right]
 -(1-\ballalpha_d)b_r^2.
\end{align*}
This calculation is algebraic and holds for any solution of the Helmholtz equation in a neighborhood of the sphere, without a positivity assumption on $u$. To express the radial derivative in terms of the trace $b_R$, we use spherical harmonics.

A spherical harmonic of degree $\ell$ is the restriction to $\mathbb S^{d-1}$ of a homogeneous harmonic polynomial of degree $\ell$ on $\mathbb R^d$. The spaces $\mathcal Y_\ell$ of such functions are mutually orthogonal in $L^2(\mathbb S^{d-1},d\sigma)$, where $d\sigma$ is probability surface measure and $\|\cdot\|_p$ denotes the corresponding $L^p$ norm, and their direct sum is dense. They satisfy $-\Delta_{\mathbb S^{d-1}}Y=\Lambda_\ell Y$, with $\Lambda_\ell=\ell(\ell+d-2)$; see \cite[Chapter~IV]{SteinWeiss}. For $1\le k\le\dim\mathcal Y_\ell$, let $Y_{\ell,k}$ denote the elements of a real basis of $\mathcal Y_\ell$, orthonormal with respect to $d\sigma$. Separating variables, a mode $P_\ell(r)Y_{\ell,k}(\theta)$ solves $-\Delta u=u$ precisely when
\[
 P_\ell''+\frac{d-1}{r}P_\ell'+\left(1-\frac{\Lambda_\ell}{r^2}\right)P_\ell=0.
\]
Writing $P_\ell=r^\ell V_\ell$ in this equation gives
\[
 V_\ell''+\frac{d+2\ell-1}{r}V_\ell'+V_\ell=0.
\]
We use the profiles $U_n$ and $q_n$ of Lemma~\ref{lem:dimension-shift}; in particular $U=U_d$ and $q=q_d$.

Regularity at the origin selects $V_\ell$ proportional to $U_{d+2\ell}$. For $\ell\ge1$ we use the normalization
\[
 P_\ell(r)=-U'(j)\left(\frac rj\right)^\ell\frac{U_{d+2\ell}(r)}{U_{d+2\ell}(j)}
 =-U'(j)\frac{(r/j)^{-\zeta}J_{\zeta+\ell}(r)}{J_{\zeta+\ell}(j)},
\]
where $\zeta=d/2-1$. The strict increase of $j_n$ along dimensions of the same parity gives $P_\ell>0$ on $(0,j]$. The regular degree-zero factor is proportional to $U$, and $u(0)=1$ fixes its coefficient at one. Since the regular degree-one factors have nonzero first derivative at zero, $\nabla u(0)=0$ eliminates those modes. Thus on any closed centered ball contained in $\Omega\cap B(0,j)$ we have
\[
 u(r\theta)=U(r)+\sum_{\ell\ge2,k}c_{\ell,k}P_\ell(r)Y_{\ell,k}(\theta),
\]
with coefficients independent of $r$; in particular, the constant mode of $b$ is one. On any compact radial interval away from zero in such a ball, the spherical coefficients of $u$ and of each fixed radial derivative decay faster than any power of $\ell$ in the $L^2$ norm of each degree, uniformly in $r$. This follows by applying powers of $-\Delta_{\mathbb S^{d-1}}$ before projection. Thus the series can be differentiated on interior spheres, by Sobolev embedding on the sphere.

For $\ell\ge1$ set $v_\ell=P_\ell/U$ and $t_\ell=v_\ell'/v_\ell$. The factor $V_\ell=C_\ell U_{d+2\ell}$, $C_\ell>0$, satisfies $V_\ell'<0$ on $(0,j)$. By Lemma~\ref{lem:dimension-shift},
\[
 t_\ell=\frac\ell r+q_d-q_{d+2\ell},\qquad
 0<\frac\ell r<t_\ell(r)<\frac\ell r+q(r)\qquad(0<r<j).
\]
In particular $v_\ell'>0$. For $\ell=1$, the first identity in~\eqref{eq:dimension-shift} and our normalization give $P_1=-U'$, so that $v_1=q$ and $t_1=q'/q$. These are the modes obtained by infinitesimal translations of $U$.

By the radial factors just described, $b_r(R,\cdot)=T_Rb_R$, where $T_RY_{\ell,k}=t_\ell(R)Y_{\ell,k}$ and $t_0=0$. The critical identity~\eqref{nd:eq:critical-factor}, in eigenvalue-one coordinates with $q'(R)=\ballalpha_d q(R)^2$, gives
\[
 2(1-\ballalpha_d)q(R)-\frac{d-1}{R}=-\frac{d-1}{R^2t_1(R)}.
\]
Consequently the linear part of the concavity identity is the operator
\[
 L_R:=-R^{-2}\Delta_{\mathbb S^{d-1}}-\frac{d-1}{R^2t_1(R)}T_R.
\]
Its eigenvalues satisfy $\mu_0=\mu_1=0$ and, setting $s_\ell=t_\ell/\Lambda_\ell$ for $\ell\ge1$,
\[
 \mu_\ell=\frac{\Lambda_\ell}{R^2}\left(1-\frac{s_\ell(R)}{s_1(R)}\right).
\]
Thus positivity of $\mu_\ell$ for $\ell\ge2$ reduces to comparing $s_\ell$ with the ratio for the translation mode. The radial equations for $P_\ell$ and $U$ give $v_\ell''+((d-1)/r-2q)v_\ell'=\Lambda_\ell v_\ell/r^2$. Thus
\[
 s_\ell'=r^{-2}+\left(2q-\frac{d-1}{r}\right)s_\ell-\Lambda_\ell s_\ell^2.
\]
Since $v_\ell$ is $r^\ell$ times a positive analytic function of $r^2$ near zero, $s_\ell(r)=1/((\ell+d-2)r)+O(r)$, so $s_\ell>s_{\ell+1}$ near zero. At a first contact, their common value $s$ would be positive by $t_\ell>0$, and $(s_\ell-s_{\ell+1})'=(\Lambda_{\ell+1}-\Lambda_\ell)s^2>0$, contrary to contact from positive values. Hence $s_{\ell+1}<s_\ell$ on $(0,j)$ and $\mu_\ell>0$ for $\ell\ge2$. Thus the kernel of $L_R$ consists exactly of the harmonics of degrees zero and one.

Positivity of $\mu_\ell$ alone does not suffice for the local comparison: we need a uniform bound controlling the quadratic term involving $b_r$. For $\ell\ge2$, the decrease of $s_\ell$ and the bound $t_\ell(R)<\ell/R+q(R)$ give
\[
 \mu_\ell\ge\frac{1-s_2(R)/s_1(R)}{R^2}\Lambda_\ell,
 \qquad 1+t_\ell(R)^2\le C_d\Lambda_\ell,
\]
since $\Lambda_\ell\ge\ell^2$.
The multipliers of $T_R$ and $L_R$ grow at most linearly and quadratically, respectively. Thus on smooth traces both operators act by approximation with finite harmonic sums and are symmetric with respect to $d\sigma$.

Substituting $b_r=T_Rb_R$ in the quadratic identity gives
\begin{equation}\label{eq:critical-identity}
 \frac{uu_{rr}-(1-\ballalpha_d)u_r^2}{U(R)^2}
 =b_R L_R b_R-(1-\ballalpha_d)(T_R b_R)^2.
\end{equation}
The identity holds for any Helmholtz solution in a neighborhood of the closed critical ball, since the radial derivative is given by the same multipliers even if the constant and degree-one modes are present. For the normalized eigenfunction $b_R$ has mean one and no degree-one modes. Hence by orthogonality the preceding multiplier bounds give
\begin{equation}\label{eq:trace-coercivity}
 \int b_R L_R b_R\ge c_d\left(
 \|T_R b_R\|_2^2+\|b_R-1\|_2^2+
 \|\nabla_{\mathbb S^{d-1}}b_R\|_2^2\right).
\end{equation}
Here and below sphere integrals use $d\sigma$; $c_d>0$ depends only on the dimension.

To compare the optimal exponents, set $\delta:=\ballalpha_d-\alpha(\Omega)$ (whose sign is not yet known). Write $b=b_R$ and $q_R=q(R)$ on the sphere. The radial component of $M_{\alpha(\Omega)}(u)\ge0$ gives $uu_{rr}-(1-\alpha(\Omega))u_r^2\le0$. Since $u_r(R,\cdot)=U(R)(T_Rb-q_Rb)$, by~\eqref{eq:critical-identity} we obtain
\begin{equation}\label{eq:point}
 bL_R b-(1-\ballalpha_d)(T_R b)^2
 =\frac{uu_{rr}-(1-\ballalpha_d)u_r^2}{U(R)^2}
 \le\delta(T_R b-q_R b)^2.
\end{equation}

Notice finally that a constant trace forces $\Omega=B(0,j)$. Indeed, the mean of $b$ is one, and since $P_\ell(R)>0$ for $\ell\ge1$, all the nonconstant modes of $u$ then vanish throughout the interior ball. Analytic continuation gives $u=U$ in $\Omega$, where $U$ is extended by its entire radial Helmholtz solution. Positivity prevents $\Omega$ from crossing the first nodal sphere of $U$, and the zero boundary condition excludes any boundary point inside it.

\subsection{From the critical trace to the Hausdorff distance}\label{sec:convergence}

For qualitative stability in the plane, see Gallo and Moraschi~\cite[Theorem~1.2]{GMplanar}.

To derive the quantitative Hausdorff bound~\eqref{eq:hausdorff-modulus} from the interior trace estimate, we extend a planar propagation argument to arbitrary dimensions.

We first record a compactness argument also used in Section~\ref{sec:symmetric-proof} (see also~\cite[Section~2.3]{Henrot06}).

\begin{lemma}[Convergence of eigenfunctions]\label{lem:domain-convergence}
Let $\Omega_i$ and $\Omega$ be bounded open convex domains, with $\Omega\ne\emptyset$, such that $\overline{\Omega_i}\to\overline\Omega$ in Hausdorff distance. Then $\lambda_1(\Omega_i)\to\lambda_1(\Omega)$, and the positive first eigenfunctions normalized by their maxima satisfy $u_i\to u$ in $C^k_{\rm loc}(\Omega)$ for every $k$, and their extensions by zero converge uniformly on $\mathbb R^d$. Their maximum points converge to the maximum point of $u$. Moreover,
\[
 \limsup_i\alpha(\Omega_i)\le\alpha(\Omega).
\]
\end{lemma}
\begin{proof}
The limit argument in Section~\ref{sec:general-levels}, now with $D_i=\Omega_i$, proves both convergence assertions for the eigenfunctions and convergence of the eigenvalues. Any cluster point of the maximum points has limiting value one by uniform convergence and therefore belongs to $\Omega$; uniqueness of the maximum yields convergence of these points. Finally, along a subsequence realizing $\alpha_\infty:=\limsup_i\alpha(\Omega_i)$, we have $M_{\alpha(\Omega_i)}(u_i)\ge0$. The $C^2_{\rm loc}$ convergence gives $M_{\alpha_\infty}(u)\ge0$, hence
\[
 \limsup_i\alpha(\Omega_i)\le\alpha(\Omega).\qedhere
\]
\end{proof}

\mainproof{thm:hausdorff}
We first prove~\eqref{eq:hausdorff-modulus} and~\eqref{eq:linear-interior}. Section~\ref{sec:sharpness} establishes optimality.

\smallskip\noindent\emph{Estimate on the critical sphere.}
Return to $\lambda=1$ and center at the maximum. For a sequence with $\rho(\Omega)\to0$, first place a minimizing Hausdorff center at the origin. By Lemma~\ref{lem:domain-convergence} the maximum point $x_\Omega$ tends to zero. Translating by $-x_\Omega$ increases the distance to the fixed ball by at most $|x_\Omega|$. In these new coordinates we therefore have
\[
 h:=d_H(\overline\Omega,\overline{B(0,j)})\to0,\qquad
 u\to U\quad\text{in } C^k_{\rm loc}(B(0,j)).
\]
In particular $h\ge\rho(\Omega)$. We only need $h\to0$, with no rate in terms of $\rho$. Since $R=R_d<j$ is fixed, the closed critical ball lies inside $\Omega$ for sufficiently small $\rho(\Omega)$, and $b=u(R\,\cdot)/U(R)\to1$ uniformly by interior convergence.

Recall that $\delta=\ballalpha_d-\alpha(\Omega)$ is of unknown sign. To absorb the quadratic term in~\eqref{eq:point}, we use the small oscillation of $b$ and restrict integration to the positive region of $L_Rb$. For a nonball set $b_-=\min b$, $b_+=\max b$, $\omega=1-b_-/b_+$, and
\[
 E=\int bL_Rb,\qquad J=\int b(L_Rb)_+.
\]
Since $L_R1=0$ and $L_R$ is symmetric, $\int L_Rb=0$. Using $0\le b-b_-\le\omega b$, we obtain
\[
 0<E=\int(b-b_-)L_Rb\le\int(b-b_-)(L_Rb)_+\le\omega J,
\]
where strict positivity follows from~\eqref{eq:trace-coercivity} and the characterization of a constant trace. Integrating~\eqref{eq:point} over $S_+:=\{L_Rb>0\}$ and using~\eqref{eq:trace-coercivity}, we obtain
\[
 J\le(1-\ballalpha_d)\int(T_Rb)^2+\delta\int_{S_+}(T_Rb-q_Rb)^2
 \le\frac{1-\ballalpha_d}{c_d}\omega J+\delta\int_{S_+}(T_Rb-q_Rb)^2.
\]
Here the integral multiplying $\delta$ is kept on $S_+$ because the sign of $\delta$ is still unknown. Since $\omega\to0$ as $\rho\to0$, for sufficiently small $\rho$ we have $0<J/2\le\delta\int_{S_+}(T_Rb-q_Rb)^2$. In particular $\delta>0$. By~\eqref{eq:boundary-control}, $\|\nabla u\|_\infty\le1$, and
\[
 \int_{S_+}(T_Rb-q_Rb)^2=\frac{1}{U(R)^2}\int_{S_+}u_r^2\le\frac{1}{U(R)^2}.
\]
We conclude that $J\le C_d\delta$ and $E\le C_d\delta\omega$. Applying~\eqref{eq:trace-coercivity} again yields
\begin{equation}\label{eq:deficit-trace}
 \|u(R\,\cdot)-U(R)\|_2^2\le C_d\delta\omega\le C_d\delta.
\end{equation}

\smallskip\noindent\emph{Linear control in the interior.}
The positive-part estimate gives more information than the energy bound alone. Since $b_-\ge1/2$ for small $\rho$ and $\int L_Rb=0$, we have
\[
 \|L_Rb\|_1=2\int(L_Rb)_+\le4J\le C_d\delta.
\]
Let $\Pi_\ell$ be the orthogonal projection onto $\mathcal Y_\ell$, and put $N_\ell=\dim\mathcal Y_\ell$. The sum $\sum_k Y_{\ell,k}(\theta)^2$ is constant by rotation invariance and equals $N_\ell$ by integration. Cauchy--Schwarz thus bounds the projection kernel in absolute value by $N_\ell$. For $\ell\ge2$,
\[
 \|\Pi_\ell b\|_\infty\le \frac{N_\ell}{\mu_\ell}\|L_Rb\|_1
 \le C_d(1+\ell)^{d-1}\delta,
\]
where the crude dimension bound follows by counting monomials. For $0<t<t'<R$, the factorization of $P_\ell$ and $U_{d+2\ell}(R)\to1$ give
\[
 \sup_{0\le r\le t'}\frac{P_\ell(r)}{P_\ell(R)}
 \le C_d(t'/R)^\ell.
\]
Indeed, $0\le1-U_n(R)\le R^2/(2n)$ for $n=d+2\ell$ by integrating~\eqref{eq:dimension-shift}. The constant and linear modes of $u-U$ vanish. Summing the preceding bounds, with the factor $U(R)$ converting the quotient back to $u$, yields $\|u-U\|_{L^\infty(B(0,t'))}\le C_{d,t'}\delta$. Interior estimates for $-\Delta(u-U)=u-U$ give~\eqref{eq:linear-interior} by taking $t'=(t+R)/2$.

\smallskip\noindent\emph{Detecting a deviation near the boundary.}
To relate~\eqref{eq:deficit-trace} to the geometry, we locate a difference between the eigenfunctions near the boundary and propagate it to any fixed sphere of radius $R_0\in(0,j)$. Let $h_+=\max_{\overline\Omega}|x|-j$ and $h_-=j-\min_{\theta}h_\Omega(\theta)$. For a nonball both quantities are positive. Otherwise one of $\Omega$ and $B(0,j)$ would be properly contained in the other, contrary to strict domain monotonicity since both first eigenvalues are one. By the characterization of the Hausdorff distance between convex bodies through support functions, $h=\max(h_+,h_-)$. Thus $B(0,j-h_-)\subset\Omega\subset B(0,j+h_+)$. Estimate~\eqref{eq:boundary-control} is uniform here, since $\lambda=\max u=1$.

We claim that for some $r>R_0$, with $j-r\asymp h$ and $\overline{B(0,r)}\subset\Omega$, the difference $v=u-U$ satisfies $|v|\le Ch$ on the whole sphere and has a fixed sign with $|v|\ge ch$ on a cap of angular radius $c'\sqrt h$. The constants depend only on $d,R_0$. We construct two caps on the same sphere on which the values of $u$ are separated by a positive multiple of $h$.

Fix $0<\varepsilon\le1/2$, to be chosen below, and set $r=j-h_--\varepsilon h$. In particular $j-r\asymp h$ once $\varepsilon$ is fixed, $\overline{B(0,r)}\subset\Omega$ and $r>R_0$ for small $h$. Let $Q=(j+h_+)e_+\in\partial\Omega$. Taking the midpoints between $Q$ and the points of $B(0,j-h_-)$ gives, by convexity, $B(Q/2,(j-h_-)/2)\subset\Omega$. Since $r>|Q|/2$ for small $h$, the distance of $re_+$ from the boundary of this ball is
\[
 \frac{j-h_-}{2}-\left(r-\frac{|Q|}{2}\right)=\frac{h_++h_-}{2}+\varepsilon h\ge h/2.
\]
If $t$ is the angle from $e_+$, we have
\[
 |r\theta-Q/2|^2=(r-|Q|/2)^2+r|Q|(1-\cos t).
\]
Since $r-|Q|/2\to j/2$, the distance from $Q/2$ increases by at most $Ct^2$ relative to $t=0$ (divide the difference of the squares by the sum of the distances). Thus for $t\le c_*\sqrt h$, with $c_*>0$ sufficiently small, the distance from the boundary of the auxiliary ball is at least $h/8$. On the sphere of radius $j/8$ centered at $Q/2$, $u$ is uniformly positive by interior convergence, since this sphere lies in $B(0,3j/4)$ for small $h$. The cap points lie in the annulus between this sphere and the boundary of the auxiliary ball. Comparing the superharmonic $u$ with the harmonic radial function on this annulus, equal to a fixed positive constant on the inner sphere and zero on the outer one, yields $u(r\theta)\ge c_1h$ on the cap. The constant $c_1$ can be chosen independently of $\varepsilon\le1/2$: the annular radii $a=j/8$ and $b=(j-h_-)/2$ stay uniformly separated, and the magnitude of the radial derivative of the harmonic barrier with inner value $m_0>0$ is $m_0s^{1-d}/\int_a^b t^{1-d}\dd t$ at radius $s\in[a,b]$, which is uniformly bounded below by a positive constant.

We next choose a supporting plane $x\cdot e_-=j-h_-$. At an angle $t$ from $e_-$ the distance to the plane is
\[
 j-h_- -r\cos t=\varepsilon h+r(1-\cos t)\le\varepsilon h+jt^2/2.
\]
The distance to $\partial\Omega$ is no greater than the distance to the plane. By the boundary estimate, choosing $\varepsilon$ and then $0<c'\le c_*$ sufficiently small gives $u(r\theta)\le c_1h/4$ on the cap $t\le c'\sqrt h$.

Since $U(r)$ is constant on the sphere, if $U(r)\le c_1h/2$, then $v\ge c_1h/2$ on the first cap; otherwise $v\le-c_1h/4$ on the second one. In either case we have a cap of angular radius at least $\min(c_*,c')\sqrt h$. Following each ray to the boundary gives $\operatorname{dist}(r\theta,\partial\Omega)\le j+h_+-r=O(h)$. The boundary estimate for $u$ and the simple zero of $U$ then give $|v(r\theta)|\le Ch$ on the whole sphere. This proves the claim.

\smallskip\noindent\emph{Propagation of the estimate to the interior.}
Let $f=v(r\,\cdot)$, changing its sign if necessary so that it is positive on the cap. The sign of $f$ is controlled only on the cap, so we need a nonnegative test function concentrated there. Since high-degree components decay rapidly towards the interior, we choose a spherical polynomial of degree $O(h^{-1/2})$.

Fix an integer $k$ with $2k>d-1$, and for integers $m\ge2$ use the nonnegative zonal Fej\'er-type kernel
\[
 K_m(t)=c_m\left(\frac{\sin(mt/2)}{\sin(t/2)}\right)^{2k},
 \qquad \int_{\mathbb S^{d-1}}K_m\dd\sigma=1.
\]
Here $t$ is the angle from the cap center $e$, so $\cos t=\theta\cdot e$. By the finite geometric-sum identity the squared quotient is a polynomial in $\cos t$ of degree $m-1$. Thus $K_m$ is the restriction to the sphere of a polynomial of degree $L=k(m-1)$ and has no harmonic components above degree $L$. The absolute value of the quotient is bounded by $\min(m,C/t)$ and bounded below in modulus by $cm$ for $0\le t\le1/m$. Integrating with the spherical density proportional to $\sin^{d-2}t$ gives
\[
 c_m\asymp m^{d-1-2k},\qquad
 \int_{t>A/m}K_m\dd\sigma\le C A^{d-1-2k}\quad(A\ge1).
\]
Since $\|K_m\|_1=1$ and $\|K_m\|_\infty\le Cm^{d-1}$, we have $\|K_m\|_2\le Cm^{(d-1)/2}$.
For $d=2$ the angular density is constant and the same estimates hold.
With $m=\lceil A/(c'\sqrt h)\rceil$, the mass $\tau$ outside the cap is at most $CA^{d-1-2k}$. By the bounds in the claim,
\[
 \int K_m f\dd\sigma\ge ch(1-\tau)-Ch\tau\ge ch/2
\]
if $A$ is sufficiently large, fixed independently of $h$.

Both $u$ and $U$ solve the Helmholtz equation with eigenvalue one in the ball of radius $r$, and their difference has zero constant mode. Thus, for each harmonic of degree $\ell\ge1$, the ratio between its radial factors at $r$ and at $R_0$ is bounded above by $(r/R_0)^\ell$, since $P_\ell=r^\ell V_\ell$ and $V_\ell$ decreases. Because $K_m$ has no harmonic components above degree $L$, orthogonality and Cauchy--Schwarz give
\[
 ch/2\le C m^{(d-1)/2}\|\Pi_{\le L}v(r\,\cdot)\|_2
 \le C m^{(d-1)/2}(j/R_0)^L\|v(R_0\,\cdot)\|_2,
\]
where $\Pi_{\le L}$ is the orthogonal projection onto degrees at most $L$. Since $m\asymp h^{-1/2}$ and $L\le C/\sqrt h$, the factor $h m^{-(d-1)/2}$ is comparable to $h^{(d+3)/4}$. We have thus proved that, for $h>0$ sufficiently small,
\begin{equation}\label{eq:interior-inverse}
 \|u(R_0\,\cdot)-U(R_0)\|_2\ge
 c h^{(d+3)/4}\exp(-C/\sqrt h)\ge c'\exp(-C'/\sqrt h),
\end{equation}
with constants depending on $d,R_0$. Taking $R_0=R$ and combining~\eqref{eq:interior-inverse} with~\eqref{eq:deficit-trace}, we have
\[
 \delta\ge c\exp(-C/\sqrt h)\ge c\exp(-C/\sqrt{\rho(\Omega)}),
\]
where the last inequality uses $h\ge\rho(\Omega)$. This proves~\eqref{eq:hausdorff-modulus}. Taking logarithms and adjusting the constant gives the equivalent estimate
\[
 \rho(\Omega)\le \frac{C_d}{[\log(e/(\ballalpha_d-\alpha(\Omega)))]^2}.
\]

\subsection{Sharpness of the logarithmic modulus}\label{sec:sharpness}
The preceding propagation argument suggests perturbing the radial eigenfunction by a high-degree mode, exponentially small on fixed interior balls, and using its first radial zero to define a convex domain.

We return to the unit-ball coordinates of Section~\ref{sec:ball-general}, with $\zeta=d/2-1$, $j=j_d$, radial eigenfunction $\phi$ and boundary slope $\beta_*=-\phi'(1)$. Unlike the upper bound obtained by testing radial derivatives on the critical sphere, a lower bound for the optimal exponent of the perturbed eigenfunction requires control of its full Hessian throughout the domain.

\begin{proposition}[Sharpness]\label{prop:no-holder}
For every $d\ge2$ there are analytic uniformly convex nonballs $\Omega_\ell$ with $\lambda_1(\Omega_\ell)=j_d^2$ and constants $c,C>0$, $0<\tau<1$, such that, along the even positive integers sufficiently large,
\begin{equation}\label{eq:exponential-obstruction}
 c\ell^{-2}\le\rho(\Omega_\ell)\le C\ell^{-2},\qquad
 0<\ballalpha_d-\alpha(\Omega_\ell)\le C\tau^\ell.
\end{equation}
\end{proposition}
\begin{proof}
Let $e_1,\ldots,e_d$ be the coordinate unit vectors. Set $Y_\ell(\theta)=\operatorname{Re}[(\theta_1+i\theta_2)^\ell]$. We take even $\ell$ to preserve central symmetry. To produce a deformation at the scale allowed by the $C^2$ control of this perturbation, we choose $\epsilon_\ell=\kappa/\ell^2$ with $0<\kappa\le1$ small and fixed. Put
\[
 W_\ell(r)=\frac{P_\ell(jr)}{-U'(j)}=\frac{r^{-\zeta}J_{\zeta+\ell}(jr)}{J_{\zeta+\ell}(j)},\qquad
 u_\ell(r,\theta)=\phi(r)+\epsilon_\ell W_\ell(r)Y_\ell(\theta).
\]
Both terms extend analytically across zero and solve the same Helmholtz equation with eigenvalue $j^2$. By Section~\ref{sec:critical-sphere}, $W_\ell(r)=r^\ell S_\ell(r)$ with $S_\ell(r)=U_n(jr)/U_n(j)$, $n=d+2\ell$. In particular $W_\ell(1)=1$. By~\eqref{eq:dimension-shift} and $j_{n+2}>j_n$, for $0\le s\le j_n$ we have
\[
 0\le-U_n'(s)=\frac sn U_{n+2}(s)\le\frac sn,\qquad
 1-\frac{s^2}{2n}\le U_n(s)\le1.
\]
Evaluating at $s=j_n$ gives $j_n^2\ge2n$. Hence $2j<j_n$ for large $\ell$, and the same bounds on $[0,2j]$ give $S_\ell=1+O(\ell^{-1})$ uniformly on $[0,2]$.

Let $Z_\ell(x)=W_\ell(r)Y_\ell(\theta)$. Since $\|Y_\ell\|_\infty=1$, we have $|Z_\ell(x)|\le C|x|^\ell$ for $|x|\le2$. For $\ell\ge2$, $|x|\le1+1/\ell$ and $y\in B(x,1/\ell)$, we have $|y|\le1+2/\ell\le2$, so
\[
 |Z_\ell(y)|\le C(1+2/\ell)^\ell\le Ce^2.
\]
The rescaled function $Z_\ell(x+\cdot/\ell)$ solves the Helmholtz equation with eigenvalue $j^2/\ell^2$ on the unit ball. Interior estimates there yield $|D^kZ_\ell(x)|\le C_k\ell^k$ for every fixed $k$, with $C_k$ independent of $\kappa$. In particular the perturbation is $O(\epsilon_\ell\ell^2)$ in $C^2$ on $B(0,1+1/\ell)$, and tends to zero in $C^1$. Also, for fixed $0<r_0<\tau<1$, applying interior estimates on $B(0,\tau)$ to the same equation gives $\|Z_\ell\|_{C^k(\overline{B(0,r_0)})}\le C_{k,r_0,\tau}\tau^\ell$. These estimates require only the supremum bound on the spherical harmonic.

To ensure convexity without changing the zero set, we divide by a positive factor so that the unperturbed profile becomes $1-|x|^2$, which is strongly concave. Using the simple zero of $\phi$ at $r=1$, we set
\[
 H(x)=\frac{\phi(|x|)}{1-|x|^2},\qquad g_\ell=\frac{u_\ell}{H}.
\]
The quotient $H$ extends analytically and positively to a neighborhood of the closed unit ball: on the unit sphere its value is $\beta_*/2$, and at zero $\phi$ is analytic in $|x|^2$. On $B(0,1+1/\ell)$, for large $\ell$, we have
\[
 g_\ell=1-|x|^2+\epsilon_\ell H^{-1}W_\ell Y_\ell,
 \qquad D^2g_\ell=-2I+O(\kappa)\le-I
\]
by the $C^2$ bound and smooth positivity of $H$, once $\kappa$ is fixed sufficiently small. The preceding estimates also give $g_\ell(0)=1$ and $g_\ell=1-|x|^2+O(\epsilon_\ell)$ uniformly on this ball. Since $\epsilon_\ell=O(\ell^{-2})$, for large $\ell$ the function is positive on the sphere of radius $1-1/\ell$ and negative on the sphere of radius $1+1/\ell$. By strong concavity, $\Omega_\ell=\{g_\ell>0\}\cap B(0,1+1/\ell)$ is convex, with closure strictly inside the outer sphere. Along each ray the positivity interval starts at zero and ends at a unique zero $r=1+\eta^{(\ell)}(\theta)$ in the shell, so this radial graph is its boundary. At a boundary point the equation $g_\ell=0$ gives $\eta^{(\ell)}(2+\eta^{(\ell)})=O(\epsilon_\ell)$, hence $|\eta^{(\ell)}|\le C\epsilon_\ell$. Since $\nabla g_\ell$ is uniformly close to $-2x$ in the shell, it is bounded above and separated from zero on the graph; its radial derivative is strictly negative. The graph is analytic by the implicit function theorem. With the convention that spheres have positive principal curvatures, its second fundamental form on tangent vectors is $-D^2g_\ell/|\nabla g_\ell|$. The $C^2$ bound and $D^2g_\ell\le-I$, together with the upper and lower bounds on $|\nabla g_\ell|$, give $0<c\le\kappa_i^{(\ell)}\le C$ for all principal curvatures, with constants independent of $\ell$.

Write $\eta=\eta^{(\ell)}(\theta)$. Since $H=\beta_*/2$ and $W_\ell=1$ on the unit sphere, we have $g_\ell(\theta)=2\epsilon_\ell Y_\ell(\theta)/\beta_*$. The $C^1$ estimates give $\partial_r g_\ell(r\theta)=-2r+O(\ell\epsilon_\ell)$, which is $-2+O(\ell\epsilon_\ell)$ along the segment between $r=1$ and $r=1+\eta$, by $|\eta|\le C\epsilon_\ell$. The mean value theorem therefore gives
\[
 0=\frac{2\epsilon_\ell}{\beta_*}Y_\ell(\theta)+\big(-2+O(\ell\epsilon_\ell)\big)\eta.
\]
Using again $|\eta|\le C\epsilon_\ell$, we obtain, uniformly in $\theta$,
\[
 \eta^{(\ell)}=\epsilon_\ell Y_\ell/\beta_*+O(\ell\epsilon_\ell^2).
\]
The positive solution $u_\ell=Hg_\ell$ vanishes on the boundary and is therefore the first eigenfunction of $\Omega_\ell$ with eigenvalue $j^2$.

The radial inclusions give $\rho(\Omega_\ell)\le Cj\epsilon_\ell$. Since $\ell$ is even, the opposite points in the directions $\pm e_1$ have the same radius $1+\epsilon_\ell/\beta_*+O(\ell\epsilon_\ell^2)$. No translation of the comparison ball can decrease the maximum distance of these opposite points from its center below that radius. Indeed, if the two points are $\pm a_\ell e_1$, then $\max_\pm|\pm a_\ell e_1-c|\ge a_\ell$ for every $c$, by the triangle inequality. Hence $\rho(\Omega_\ell)\ge j(a_\ell-1)\ge j\epsilon_\ell/(2\beta_*)$ for large $\ell$. Thus $\rho\asymp\epsilon_\ell$ and the domains are not balls.

To estimate $\alpha(\Omega_\ell)$, we distinguish a collar near the boundary and a fixed interior ball. In the collar, the same factorization $u_\ell=Hg_\ell$ with $D^2g_\ell\le-I$ controls the concavity of the eigenfunction. Fix $\alpha_0=(1+\ballalpha_d)/2<1$ and write $g=g_\ell$. For a unit vector $v$ write $H_v=\nabla H\cdot v$ and $g_v=\nabla g\cdot v$. The product rule gives
\begin{align*}
 M_{\alpha_0}(Hg)[v,v]
 &=H^2M_{\alpha_0}(g)[v,v]+g^2M_{\alpha_0}(H)[v,v]-2\alpha_0Hg H_v g_v\\
 &\ge H^2g+(1-\alpha_0)H^2g_v^2-Cg^2-2\alpha_0Hg H_v g_v\\
 &\ge cg-C'g^2,
\end{align*}
where we used
\[
 2\alpha_0 H g |H_v g_v|
 \le (1-\alpha_0)H^2g_v^2+
 \frac{\alpha_0^2}{1-\alpha_0}g^2H_v^2.
\]
The constants are uniform in $\ell$ and $v$ since $H$ is bounded away from zero and has bounded derivatives on a fixed neighborhood of the closed unit ball. For $r\ge1-h_0$ in $\Omega_\ell$, the bound $g=1-r^2+O(\epsilon_\ell)$ gives $0<g\le2h_0+C\epsilon_\ell$. Choosing $h_0>0$ small and then $\ell$ large gives $M_{\alpha_0}(u_\ell)\ge0$ throughout the collar.

On the remaining compact ball $K=\overline{B(0,1-h_0)}$, we use the concavity matrix introduced in Section~\ref{sec:general-levels}. Notice that $M_{\ballalpha_d}(\phi)\ge0$, whereas $M_0(\phi)=\phi^2D^2(-\log\phi)\ge c_0 I$ on $K$ by Lemma~\ref{lem:strict} and positivity of $\phi$ there. Since $M_\alpha$ is affine in $\alpha$, for $0<\eta<\ballalpha_d/2$ we have
\[
 M_{\ballalpha_d-\eta}(\phi)=\left(1-\frac\eta{\ballalpha_d}\right)M_{\ballalpha_d}(\phi)+\frac\eta{\ballalpha_d} M_0(\phi)\ge c\eta I\quad\text{on }K,
\]
where $c=c_0/\ballalpha_d>0$. Thus decreasing the exponent creates a uniform margin of concavity even at the center.

Choose $1-h_0<\tau<1$. The interior estimate for $Z_\ell$ established above gives $\|u_\ell-\phi\|_{C^2(K)}\le C\epsilon_\ell\tau^\ell$. Here $K\subset\Omega_\ell$ for large $\ell$ by the radial inclusions. The polynomial expression for $M_\alpha$ then gives, uniformly for $0<\eta<\ballalpha_d/2$,
\[
 M_{\ballalpha_d-\eta}(u_\ell)\ge (c\eta-C\epsilon_\ell\tau^\ell)I\quad\text{on }K.
\]
Taking $\eta=2C\epsilon_\ell\tau^\ell/c$ (which is less than $\ballalpha_d/2$ for large $\ell$), we obtain concavity of $u_\ell^{\ballalpha_d-\eta}$ on $K$. Since $\ballalpha_d-\eta<\alpha_0$, we have $M_{\ballalpha_d-\eta}(u_\ell)\ge M_{\alpha_0}(u_\ell)\ge0$ on the collar as well. By convexity of $\Omega_\ell$, this proves $\alpha(\Omega_\ell)\ge \ballalpha_d-\eta$. The strict bound $\alpha(\Omega_\ell)<\ballalpha_d$ follows from the local comparison already established in Section~\ref{sec:uniform-local}. This proves \eqref{eq:exponential-obstruction}.
\end{proof}

An inverse bound $\rho(\Omega)\le C[\log(e/(\ballalpha_d-\alpha(\Omega)))]^{-\gamma}$ with $\gamma>2$ would give $c\ell^{-2}\le C'\ell^{-\gamma}$ along this sequence, a contradiction. This proves sharpness in Theorem~\ref{thm:hausdorff}. In particular no positive power of $\rho$ can bound the deficit from below.\hfill\qedsymbol

For the optimality of the logarithmic exponent in the centrally symmetric classes ($3\le d\le5$) of Theorem~\ref{thm:symmetric-global}, take instead $\ell$ divisible by four and replace $Y_\ell$ by
\[
 Y_\ell(\theta)=\frac1{d-1}\sum_{1\le i<j\le d}\operatorname{Re}\big[(\theta_i+\mathrm{i}\theta_j)^\ell\big].
\]
This is the restriction of a homogeneous harmonic polynomial invariant under all signed permutations. Its supremum norm is at most one since $(\theta_i^2+\theta_j^2)^{\ell/2}\le\theta_i^2+\theta_j^2$, and $Y_\ell(e_1)=1$. The proof of Proposition~\ref{prop:no-holder} thus applies to this harmonic and gives analytic uniformly convex domains with the required symmetries satisfying \eqref{eq:exponential-obstruction}. Their normalized centered inradii tend to $j_d>R_d$. In dimensions six through eight the same examples satisfy~\eqref{eq:center-conditions} for large $\ell$, since the perturbation vanishes to order $\ell$ at the origin and symmetry fixes the maximum there.

\section{Global comparison and rigidity}\label{sec:symmetric-proof}
\subsection{Symmetry and the inradius}
Unlike in the local case, we cannot use closeness to the ball to ensure that the critical sphere is contained in the domain. We first derive geometric estimates from the symmetries. We then give a spectral criterion which applies even if the critical sphere meets the boundary.

We use the following consequence of irreducibility: if a symmetric matrix $M$ satisfies $gMg^{\mathsf T}=M$ for every $g\in G$, its eigenspaces are $G$-invariant and hence $M=(\tr M/d)I$.

\begin{lemma}[Symmetry and the centered inradius]\label{lem:symmetric-inradius}
Suppose a bounded open convex domain is centrally symmetric about zero and invariant under an irreducible subgroup $G\subset O(d)$. Let $r_0=\operatorname{dist}(0,\partial\Omega)$. Then
\begin{equation}\label{eq:symmetric-inradius}
 \lambda_1(\Omega)r_0^2\ge\frac{d\pi^2}{4}.
\end{equation}
Moreover, $\max_{x\in\overline\Omega}|x|\le\sqrt d\,r_0$.
\end{lemma}
\begin{proof}
By convexity and central symmetry, $0\in\Omega$, and a supporting hyperplane at a contact point of the centered inscribed ball gives a unit vector $e$ such that $\Omega\subset\{x:|x\cdot e|<r_0\}$. Replacing $G$ by its closure, which still acts irreducibly and preserves $\Omega$, we may assume that it is compact. Invariance of $\Omega$ gives
\[
 \Omega\subset\{x:|x\cdot ge|<r_0\}\qquad(g\in G).
\]
Let $\dd g$ denote Haar probability measure on $G$. The matrix $\int_G ge\otimes ge\,\dd g$ is invariant under conjugation by $G$ and has trace one, so by the observation preceding the lemma it equals $I/d$. Equivalently, for every $v\in\R^d$,
\[
 \int_G|v\cdot ge|^2\dd g=\frac{|v|^2}{d}.
\]
For every $g\in G$, each section along $ge$ has length at most $2r_0$. Extending the first eigenfunction $u$ by zero to the corresponding slab, the one-dimensional Dirichlet Poincar\'e inequality on almost every such line gives
\[
 \int_\Omega|\partial_{ge}u|^2\dd x\ge\frac{\pi^2}{4r_0^2}\int_\Omega u^2\dd x.
\]
Averaging over $G$ and using the preceding identity with $v=\nabla u(x)$ yields
\[
 \frac{\lambda_1(\Omega)}d\int_\Omega u^2\dd x
 =\frac1d\int_\Omega|\nabla u|^2\dd x\ge\frac{\pi^2}{4r_0^2}\int_\Omega u^2\dd x.
\]
This proves~\eqref{eq:symmetric-inradius} without boundary regularity. The same averaging identity with $v=x\in\overline\Omega$ gives the outer-radius estimate:
\[
 \frac{|x|^2}{d}=\int_G|x\cdot ge|^2\dd g\le r_0^2,
 \qquad \max_{x\in\overline\Omega}|x|\le\sqrt d\,r_0.\qedhere
\]
\end{proof}

\subsection{Spectral comparison}
We keep the normalization $\lambda_1(\Omega)=1$, $u(0)=\max u=1$ and write $R=R_d$, $a=\ballalpha_d$. We allow $B(0,R)\subset\Omega$ even when the two boundaries meet. The expansion of Section~\ref{sec:critical-sphere} on each smaller centered ball follows by the same separation of variables, independently of any regularity at radius $R$. For $0<r\le R$ and $\ell\ge2$ set
\[
 D_\ell(r)=\frac{P_\ell''(r)}{P_\ell(r)}
 -(1-a)\left(\frac{P_\ell'(r)}{P_\ell(r)}\right)^2,\qquad
 D_\ell=D_\ell(R).
\]
Applying~\eqref{eq:critical-identity} to a single regular mode $P_\ell Y_{\ell,k}$ gives $D_\ell=\mu_\ell-(1-a)t_\ell(R)^2$.

\begin{lemma}[Spectral comparison up to contact]\label{lem:spectral-no-smallness}
Suppose $B(0,R)\subset\Omega$ and $D_\ell>0$ whenever some coefficient $c_{\ell,k}$ of degree $\ell\ge2$ in the expansion of $u$ is nonzero. Then
\begin{equation}\label{eq:spectral-gap-exact}
 \ballalpha_d-\alpha(\Omega)\ge
 \sum_{\ell\ge2,k}D_\ell P_\ell(R)^2c_{\ell,k}^2,
\end{equation}
and the right-hand side is positive unless $\Omega$ is a ball.
\end{lemma}
\begin{proof}
For $0<r<R$, integrate $uu_{rr}-(1-a)u_r^2\le\delta u_r^2$ over the sphere, where $\delta=a-\alpha(\Omega)$. Orthogonality gives
\[
 U(r)U''(r)-(1-a)U'(r)^2+
 \sum_{\ell\ge2,k} D_\ell(r)P_\ell(r)^2c_{\ell,k}^2
 \le\delta\int u_r(r,\theta)^2\dd\sigma\le\delta_+.
\]
The last step uses~\eqref{eq:boundary-control}. The radial term tends to zero as $r\uparrow R$. For all sufficiently large $\ell$, uniformly on $[R/2,R]$, we have $r^2D_\ell(r)\ge a\ell^2-\ell-R^2>0$ by the radial equation, as shown just below. Passing to the limit in the finitely many low degrees and using Fatou's lemma for the tail bounds the sum in~\eqref{eq:spectral-gap-exact} by $\delta_+$. If every nonconstant coefficient vanishes, then $u=U$ in $B(0,R)$ and analytic continuation and the boundary condition give $\Omega=B(0,j_d)$ as in Section~\ref{sec:critical-sphere}. Otherwise the sum is positive, so $\delta_+=\delta$.
\end{proof}

Although $\mu_\ell>0$ for $\ell\ge2$, the quadratic term involving $t_\ell$ can prevent $D_\ell$ from being positive. To determine its sign, set $\xi_\ell=RP_\ell'(R)/P_\ell(R)$. The radial equation gives
\begin{equation}\label{eq:spectral-xi}
 R^2D_\ell=\Lambda_\ell-R^2-(d-1)\xi_\ell-(1-\ballalpha_d)\xi_\ell^2.
\end{equation}
When $\Lambda_\ell>R^2$, the equation
\[
 (r^{d-1}P_\ell')'=(\Lambda_\ell/r^2-1)r^{d-1}P_\ell
\]
shows that $P_\ell'>0$ on $(0,R]$ (the right-hand side is positive and the flux at zero vanishes). On the other hand, $\xi_\ell=\ell-Rq_{d+2\ell}(R)<\ell$ by the factorization in Section~\ref{sec:critical-sphere}. Using $0<\xi_\ell<\ell$ in~\eqref{eq:spectral-xi}, we find
\[
 R^2D_\ell\ge \ballalpha_d\ell^2-\ell-R^2.
\]
The argument applies verbatim with $r$ in place of $R$ whenever $0<r\le R$ and $\Lambda_\ell>R^2$, proving the uniform estimate used in the lemma. In particular, in any dimension only finitely many degrees may have $D_\ell\le0$. We now identify the exceptional degrees for $3\le d\le8$.

\begin{lemma}[Signs of the spectral coefficients]\label{lem:spectral-low-d}
For $3\le d\le8$ the following table gives strict bounds
$a_d<R_d^2<b_d$, $j_d>J_d$ and $R_d/j_d<\tau_d$. The signs are
\[
 D_\ell<0\quad(2\le\ell<k_d),\qquad D_\ell>0\quad(\ell\ge k_d).
\]
\[
\begin{array}{c|c|cc|cc}
d&k_d&a_d&b_d&J_d&\tau_d\\ \hline
3&3&6.96&6.97&3.14&0.841\\
4&4&9.79&9.80&3.83&0.818\\
5&4&13.01&13.03&4.49&0.804\\
6&5&16.63&16.65&5.13&0.796\\
7&5&20.64&20.66&5.76&0.790\\
8&5&25.05&25.06&6.38&0.785
\end{array}
\]
\end{lemma}
\begin{proof}
All terminating decimals in this proof and the statement denote exact rational numbers. We give the finite recursions and bounds so that the signs can be checked without evaluating Bessel functions numerically.

\emph{Bounds on the radial ratios.}
Set $z_n(y)=\sqrt y\,q_n(\sqrt y)$ for $0<y<j_n^2$. By~\eqref{eq:dimension-shift},
\[
 z_n(y)=\frac{y}{n-z_{n+2}(y)},\qquad
 U_n(\sqrt y)=U_{n+2}(\sqrt y)\left(1-\frac{z_{n+2}(y)}n\right).
\]
Fix a row and abbreviate $a=a_d$, $b=b_d$, $J=J_d$, $k=k_d$ and $m=d-1$. Take $N=46$ for even $d$ and $N=47$ for odd $d$. For $0<y\le J^2<41$, define
\[
 L_N(y)=0,\quad H_N(y)=2,\qquad
 L_n(y)=\frac{y}{n-L_{n+2}(y)},\quad
 H_n(y)=\frac{y}{n-H_{n+2}(y)}
\]
for $n=N-2,N-4,\ldots,d$. The estimate $U_N(r)\ge1-r^2/(2N)$ up to its first zero, obtained by integrating~\eqref{eq:dimension-shift}, gives $j_N^2\ge2N$ and
\[
 0<z_N(y)\le\frac{y}{N-y/2}<2.
\]
At $y=J^2$ the recursion gives $n-H_{n+2}(J^2)>1/1000$ at every step. Since both recursions are increasing in $y$, the same holds throughout the interval. Descending induction using the identity for $U_n$ thus gives $j_n>J$ and $L_n(y)<z_n(y)<H_n(y)$. In particular $j_d>J$.

\emph{Location of the minimum.}
For $y=a,b$ put
\[
 T(y,z)=(1+y/z^2-m/z)(2y-mz)-m.
\]
At $z=z_d(y)$ we have $\nu=y/z^2$, $F=1+y/z^2-m/z$ and
$T(y,z)=z^2\mathscr P_d(\nu,F)$ by~\eqref{eq:ball-model-general}. Since $y>m^2/4$, we have
\[
 \partial_z T=-\frac{(2y-mz)^2}{z^3}-m(1+y/z^2-m/z)<0.
\]
The bounds below give $T(a,H_d(a))>0>T(b,L_d(b))$. As $\nu$ decreases with the radius,~\eqref{eq:ball-ode-general} gives opposite radial derivative signs, negative at $\sqrt a$ and positive at $\sqrt b$. Proposition~\ref{prop:unique-min} gives $a<R_d^2<b$, and $b<J^2\tau_d^2$ gives the ratio bound.

\emph{Signs.} Put $s=R_d^2$, $l=L_d(a)$, $h=H_d(b)$ and
\[
 A_-=1+a/h^2-m/l,\qquad A_+=1+b/l^2-m/h.
\]
Then $0<A_-<\ballalpha_d<A_+<1$ by the bounds on $z_d$ and direct substitution. For $2\le\ell\le7$, the factorization of $P_\ell$ gives
\[
 x_\ell:=\ell-H_{d+2\ell}(b)<\xi_\ell=\ell-z_{d+2\ell}(s)
 <\ell-L_{d+2\ell}(a)=:y_\ell .
\]
For $\ell\ge k$ in this range, $\Lambda_\ell>b$ gives $\xi_\ell>0$. Thus~\eqref{eq:spectral-xi} yields
\begin{align*}
 sD_\ell&\le V_\ell:=\Lambda_\ell-a-m x_\ell-(1-A_+)(x_\ell)_+^2
 &&(2\le\ell<k),\\
 sD_\ell&\ge W_\ell:=\Lambda_\ell-b-m y_\ell-(1-A_-)y_\ell^2
 &&(k\le\ell\le7).
\end{align*}
For the upper bound we use $\xi_\ell^2\ge (x_\ell)_+^2$, which also covers negative $\xi_\ell$.

Each numerical entry below, apart from the dimension, is the floor of $1000$ times the indicated quantity. The recursions at $a,b$ suffice to reproduce all entries.
\[
\begin{array}{c|rrrr}
d&T(a,H_d(a))&-T(b,L_d(b))&-\max_{2\le\ell<k} V_\ell&
 \min_{k\le\ell\le7} W_\ell\\ \hline
3&17&8&2801&46\\
4&7&8&1365&2669\\
5&10&13&2555&816\\
6&7&10&661&3637\\
7&8&6&2008&1740\\
8&3&2&3190&111
\end{array}
\]
Finally, for $\ell\ge8$, Corollary~\ref{cor:ball-lower-bound} and the preceding large-degree estimate give
\[
 sD_\ell\ge\ballalpha_d\ell^2-\ell-s>
 \tfrac8{15}\ell^2-\ell-25.06>0.\qedhere
\]
\end{proof}

\mainproof{thm:symmetric-global}
\emph{Comparison.}
By~\eqref{eq:center-conditions} and the normalization, $u-U=O(|x|^{m_d+1})$ at zero. Projecting onto each degree $2\le\ell\le m_d$ and using $P_\ell(r)=C_\ell r^\ell+O(r^{\ell+2})$ with $C_\ell>0$ shows that all these coefficients vanish. Since $k_d=m_d+1$, Lemmas~\ref{lem:spectral-low-d} and~\ref{lem:spectral-no-smallness} now give the comparison, including rigidity.

\emph{Small deficits.}
We show that~\eqref{eq:center-conditions} and $\alpha(\Omega)\ge a/2$, with $a=\ballalpha_d$, imply a uniform diameter bound. Interior estimates in $B(0,R_d)$ give a uniform bound on the third derivatives of $u$ in $B(0,R_d/2)$. Thus for some fixed $0<t<R_d/2$ one has $u(t\theta)\le1-t^2/(4d)$ for every unit vector $\theta$. Since $u^{a/2}$ is concave, for $r>t$ with $r\theta\in\Omega$ we have
\[
 0<u(r\theta)^{a/2}\le1-\frac rt\left[1-\left(1-\frac{t^2}{4d}\right)^{a/2}\right].
\]
This bounds $r$ in terms of $d$ alone. Hence any sequence in this class with deficit tending to zero has a Hausdorff convergent subsequence by Blaschke selection. The common inner ball prevents degeneration. By Lemma~\ref{lem:domain-convergence} the limit retains the normalization and~\eqref{eq:center-conditions}, and its exponent is at least $a$. Rigidity forces a ball. Thus $\rho\to0$ along every such sequence, so Theorem~\ref{thm:hausdorff} gives the claimed small-deficit estimate.

\emph{Symmetric domains.}
By simplicity, the normalized eigenfunction inherits all the symmetries of the domain. The unique maximum point is fixed by $G$ and hence is the origin by irreducibility. The Hessian at zero commutes with $G$, so irreducibility and $\Delta u(0)=-1$ imply $D^2u(0)=-I/d$. This suffices for the derivative condition in dimension three. Central symmetry gives $D^3u(0)=0$. In dimensions three and four Lemmas~\ref{lem:symmetric-inradius} and~\ref{lem:spectral-low-d} give the required radius bound. In dimension five the bound is assumed.

For the uniform assertion in the centrally symmetric classes, $3\le d\le5$, we show that the normalized symmetry class is precompact and that strict comparison persists at its nonball limits. Let $K=\overline\Omega$ be centered at zero with $\lambda=1$, and let $r_0=\operatorname{dist}(0,\partial\Omega)$. Lemma~\ref{lem:symmetric-inradius} gives $\max_{x\in K}|x|\le\sqrt d\,r_0$.
On the other hand, $B(0,r_0)\subset\Omega$ gives $1\le\lambda_1(B(0,r_0))=j_d^2/r_0^2$, hence $r_0\le j_d$. Together with Lemma~\ref{lem:symmetric-inradius} we have
\[
 \frac{\pi\sqrt d}{2}\le r_0\le\max_{x\in K}|x|\le\sqrt d\,r_0\le\sqrt d\,j_d.
\]
By the Blaschke selection theorem and the common inner ball, this proves nondegenerate Hausdorff precompactness of the normalized class, uniformly with respect to the group.

Every limit retains~\eqref{eq:center-conditions} by the common inner ball and interior convergence in Lemma~\ref{lem:domain-convergence}. Thus the comparison is strict at every nonball limit, without any need to identify a limiting symmetry group.

Take $\delta_d$ as in Theorem~\ref{thm:hausdorff}, decreasing it if necessary. There exist $\eta_d,\gamma_d>0$ such that every normalized domain lying at Hausdorff distance less than $\eta_d$ (modulo translations) from the normalized symmetry class, and satisfying $\rho(\Omega)\ge\delta_d/2$, has $\ballalpha_d-\alpha(\Omega)\ge\gamma_d$. Otherwise choose a sequence with distances to the class tending to zero, $\rho\ge\delta_d/2$ and deficits bounded above by a sequence tending to zero. After suitable translations and extraction of a subsequence it converges to one of the limits just considered. Writing $\Omega_\infty$ for the interior of the limit and $\Omega_i$ for the translated domains, we get
\[
 \ballalpha_d\le\liminf_i\alpha(\Omega_i)
 \le\limsup_i\alpha(\Omega_i)\le\alpha(\Omega_\infty).
\]
Here the last step uses Lemma~\ref{lem:domain-convergence}. Strict comparison forces $\Omega_\infty$ to be a ball. But $\rho(\Omega_\infty)\ge\delta_d/2$, since on domains of eigenvalue one the distance to the family of radius-$j_d$ balls is $1$-Lipschitz in $d_H$. This is a contradiction. On the region $\rho<\delta_d$, we use~\eqref{eq:hausdorff-modulus}. Decreasing its constant $c_d$ to at most $\gamma_d$ gives~\eqref{eq:hausdorff-modulus} throughout the uniform neighborhood for nonballs. \hfill\qedsymbol

\begin{proof}[Verification of the examples following Theorem~\ref{thm:symmetric-global}]
The $\ell^s$ unit balls and the domains $\Omega_f$ are invariant under signed coordinate permutations. To see that the group acts irreducibly, take a nonzero vector in an invariant subspace and choose a nonzero component of index $i$. Subtracting the reflection of this vector in $x_i=0$ gives a nonzero multiple of $e_i$; by permuting the coordinates we obtain all coordinate directions. The group also contains $-I$.

The cube and the regular octahedron have the same symmetries. The standard coordinate realizations of the dodecahedron and icosahedron are invariant under sign changes and cyclic coordinate permutations in $\mathbb R^3$; these already suffice for the preceding argument.

To quantify the distance from a ball in Figure~\ref{fig:polyhedra}, rescale each domain to $\lambda_1=1$ and denote its inradius by $r_0$. In both cases the ratio of circumradius to inradius is $\sqrt3$. Thus the rescaled opposite vertices $\pm v$ satisfy $|v|=\sqrt3\,r_0\ge3\pi/2$ by Lemma~\ref{lem:symmetric-inradius}. Since $\max_{\pm}|\pm v-c|\ge |v|$ for every center $c$ and $j_3=\pi$, we get $\rho(\Omega)\ge\pi/2$.

For a three-dimensional example without central symmetry, take the intersection of $B_3$ with the four half-spaces $x\cdot v<17/20$, where $v=(\pm1,\pm1,\pm1)/\sqrt3$ has an even number of minus signs. Permutations and paired sign changes fix the maximum at zero and force the Hessian there to be scalar. The radii are $r_-=17/20$ and $r_+=1$, since each $-v$ lies in the closure while $v$ does not. Thus~\eqref{eq:radius-ratio} applies by Lemma~\ref{lem:spectral-low-d}.

In dimension five it remains to verify the radius condition. Write $K_s=\{x\in\R^5:\|x\|_s<1\}$, $1\le s\le2$, and let $r_s=5^{1/2-1/s}$ be its Euclidean inradius, by the sharp comparison of the two norms. The power mean inequality gives $K_s/r_s\subset K_1/r_1$, so by domain monotonicity and the Faber--Krahn inequality (see~\cite{Henrot06}),
\[
 r_s^2\lambda_1(K_s)\ge\tfrac15\lambda_1(K_1)
 \ge\frac{j_5^2}{5}\left(\frac{|B_5|}{|K_1|}\right)^{2/5}
 =\frac{j_5^2}{5}(2\pi^2)^{2/5}.
\]
Here $|B_5|=8\pi^2/15$ and $|K_1|=2^5/5!$. Since $j_5>4.49$ by Lemma~\ref{lem:spectral-low-d} and $\pi>3.14$, the last bound exceeds $66/5>R_5^2$ (raise to the fifth power). This proves the assertion after normalizing the eigenvalue.

Finally, use the standard realization of $W(E_8)$ generated by coordinate permutations, changes of an even number of signs and the reflection
\[
 Sx=x-\tfrac14(x_1+\cdots+x_8)(1,\ldots,1).
\]
Indeed the reflections with normals $e_i\pm e_j$ generate the first two types, and the other roots are obtained from $\tfrac12(1,\ldots,1)$ by even sign changes. The group contains $-I$, so the maximum is at zero and all odd terms vanish. In degrees two and four invariance under even sign changes forces every exponent in each monomial to be even, since all eight exponents must have the same parity. Permutation invariance thus leaves only $|x|^2$ in degree two and the span of $|x|^4$ and $\sum_i x_i^4$ in degree four. Since $\sum_i(Se_1)_i^4=11/32\ne1$, the quartic term is radial as well. After normalization, the equation $-\Delta u=u$ fixes these two terms successively as $-|x|^2/(2d)$ and $|x|^4/(8d(d+2))$, precisely those of $U$. The radius condition follows from~\eqref{eq:radius-ratio} and Lemma~\ref{lem:spectral-low-d}.
\end{proof}

\section{Dependence on the dimension}\label{sec:dimension-proof}

\mainproof[1]{thm:dimension-main}
The lower bound follows from Corollary~\ref{cor:ball-lower-bound}. We prove the remaining assertions.

\smallskip\noindent\emph{Dimensional monotonicity.}
At a contact of $f_{d+1}$ and $f_d$ with common value $F$, equation \eqref{eq:ball-ode-general} gives
\[
 (f_{d+1}-f_d)'=
 \frac{(1+\nu-F)^2}{2\nu Fd(d-1)}>0.
\]
The strict sign follows from $1+\nu-F=(d-1)/(r\widehat{q})>0$ for the dimension-$d$ profile. By \eqref{eq:ball-large-general}, the difference is strictly negative for all sufficiently large $\nu$. A zero could only be crossed upwards, so no zero or positive value is possible. Thus $f_{d+1}<f_d$ on $(0,\infty)$; evaluating at the minimum of the dimension-$d$ profile proves $\ballalpha_{d+1}<\ballalpha_d$.

\emph{Asymptotic expansion.}
We first localize the minimum away from the endpoints and then expand the profile on a fixed neighborhood of that minimum.

In dimension $d$, recall that $\widehat{q}=-\phi'/\phi$ in unit-ball coordinates and $q_d=-U_d'/U_d$ in eigenvalue-one coordinates, so $q_d(jr)=\widehat{q}(r)/j$. The coefficient $(d-1)/r$ in the eigenvalue-one Riccati equation suggests radii of order $d$. We thus introduce $x=2jr/d$ and set
\[
 \epsilon=d^{-1},\qquad Q_d(x)=q_d(dx/2)=\frac{\widehat{q}(dx/(2j))}{j},\qquad 0<x<2j/d.
\]
Then
\begin{equation}\label{eq:riccati-scaled}
 2\epsilon Q_d'=Q_d^2-2(1-\epsilon)Q_d/x+1.
\end{equation}
Since $\epsilon$ multiplies the derivative, we justify the expansion through the analytic series at zero, $Q_d(x)=\sum_{k\ge0}c_k(\epsilon)x^{2k+1}$. Substituting in~\eqref{eq:riccati-scaled} and comparing coefficients gives
\[
 c_0=\tfrac12,\qquad c_k(\epsilon)=\frac{1}{2(1+2k\epsilon)}\sum_{i+h=k-1}c_i(\epsilon)c_h(\epsilon)\quad(k\ge1).
\]
At $\epsilon=0$ the recurrence gives the Taylor coefficients $b_k:=c_k(0)>0$ of $Q=x/(1+\sigma)$, where $\sigma=\sqrt{1-x^2}$ and $Q^2-2Q/x+1=0$. The recurrence gives $0<c_k(\epsilon)\le b_k$ by induction. As the Taylor series of $Q$ converges for $|x|<1$, the series with coefficients $c_k(\epsilon)$ and all its derivatives converge uniformly on compact subintervals of $(-1,1)$, with bounds independent of $d$. For $\epsilon=1/d$ its sum agrees with $Q_d$ near zero and, by analyticity, on $(0,\min\{1,2j/d\})$. In fact $2j/d>1$: otherwise $Q_d$ would diverge at $2j/d$, whereas the series is bounded by $Q\le1$ on $[0,1)$.
Subtracting the algebraic equation for $Q$ from~\eqref{eq:riccati-scaled} and multiplying by $x$ gives
\[
 (Q-Q_d)(2-xQ-xQ_d)=2\epsilon(xQ_d'-Q_d).
\]
On $[0,x_1]$ with $0<x_1<1$, the factor $2-xQ-xQ_d\ge2-2xQ=2\sqrt{1-x^2}$ is uniformly separated from zero, since $0\le Q_d\le Q$. The numerator $xQ_d' -Q_d$ and the reciprocal of the denominator are uniformly bounded in $C^m$ by the series bounds (using $C^{m+1}$ for $Q_d$). Thus for every fixed $m\ge0$,
\[
 Q_d=Q+O(\epsilon)\quad\text{in }C^m([0,x_1])
\]
(see also the large-order Debye expansions for Bessel functions in~\cite[Sections~10.19--10.20]{DLMF}). Since $Q>0$ on $(0,1)$, the scaled profile satisfies, on compact subintervals of $(0,1)$,
\begin{equation}\label{eq:scaled-F}
 G_d(x):=d F_d(dx/(2j))=\frac{2Q_d'}{Q_d^2}=G_0(x)+O(\epsilon),\qquad G_0(x)=\frac{2}{\sigma(1-\sigma)},
\end{equation}
with any fixed number of $x$ derivatives. Indeed, $\sigma(1-\sigma)=1/4-(\sigma-1/2)^2$. The minimum of $G_0$ occurs at $x_0=\sqrt3/2$, where $G_0(x_0)=8$ and $G_0''(x_0)=192>0$. Fix a closed interval $I\subset(0,1)$ containing $x_0$ in its interior, sufficiently small that $G_0''\ge c>0$ on $I$. By~\eqref{eq:scaled-F}, for large $d$ the derivative $G_d'$ has opposite signs at the two endpoints. By Proposition~\ref{prop:unique-min}, its unique zero is $x_{*,d}=2j_dr_{*,d}/d$ and belongs to $I$. Since $G_d'(x_{*,d})=0$, we have $|G_0'(x_{*,d})|=O(d^{-1})$; the mean value theorem gives $|x_{*,d}-x_0|=O(d^{-1})$.

\emph{Expansion to arbitrary order.}
It is convenient to return to the independent variable $\nu$. The maps $\nu_d(x)=Q_d(x)^{-2}$ converge on $I$ in every fixed $C^m$ norm to $Q(x)^{-2}$ with error $O(\epsilon)$. The limiting map has strictly negative derivative there and takes the value $3$ at $x_0$. On a fixed closed interval $J$ about $3$ lying in the interior of its image, the inverse maps therefore exist for large $d$ and have uniformly bounded derivatives of every fixed order, by repeated differentiation of the inverse identity. In particular,
\[
 \mathcal H_d(\nu):=d f_d(\nu)=G_d(\nu_d^{-1}(\nu))
\]
has the same uniform bounds on $J$, and $\nu_{*,d}=\nu_d(x_{*,d})=3+O(\epsilon)$ lies in its interior. Shrink $J$ so that $\nu>1$ there.

Substituting $f_d=\epsilon \mathcal H_d$ in~\eqref{eq:ball-ode-general} gives the exact identity
\begin{equation}\label{eq:recursive-profile}
 (\nu-1)\mathcal H_d=\frac{(1+\nu-\epsilon \mathcal H_d)^2}{1-\epsilon}
             +\epsilon(2\nu \mathcal H_d\mathcal H_d'-\mathcal H_d^2).
\end{equation}
Thus $\mathcal H_d=H_0+O(\epsilon)$ in every fixed $C^m(J)$, where $H_0=(1+\nu)^2/(\nu-1)$. Every occurrence of $\mathcal H_d$ or $\mathcal H_d'$ on the right carries a factor $\epsilon$. Consequently, if $\mathcal H_d$ is known through order $k$ with error $O(\epsilon^{k+1})$ in every fixed $C^m$ norm, substitution on the right yields the expansion through order $k+1$ with error $O(\epsilon^{k+2})$ in $C^m$, using the preceding estimate in $C^{m+1}$. This proves by induction that for every $N,m\ge0$,
\[
 \mathcal H_d=\sum_{k=0}^N\epsilon^k H_k+O(\epsilon^{N+1})\quad\text{in }C^m(J).
\]
For fixed $N$ and $m$ this argument starts with bounds through order $m+N$ in $\nu$. The coefficients $H_k$ are independent of $d$.

Since $H_0'(3)=0$ and $H_0''(3)=1$, we can shrink $J$ so that $\mathcal H_d''\ge1/2$ for large $d$. For each $N$ the derivative of the truncated sum has a smooth zero near $3$ by the implicit function theorem, with $\epsilon$ now a real parameter in that finite sum. Its distance from $\nu_{*,d}$ is $O(\epsilon^{N+1})$ by the mean value theorem and the derivative estimate. The Taylor coefficients of this zero through order $N$ are unchanged by adding higher powers of $\epsilon$, since $H_0''(3)\ne0$. Taylor expansion therefore gives expansions to arbitrary order for $\nu_{*,d}$ and $\mathcal H_d(\nu_{*,d})$.

\emph{The first three coefficients.}
Writing $b=1+\nu$ and matching powers in~\eqref{eq:recursive-profile} gives
\begin{align*}
 (\nu-1)H_1&=b^2-2bH_0+2\nu H_0H_0'-H_0^2,\\
 (\nu-1)H_2&=(b-H_0)^2-2bH_1
 +2\nu(H_0H_1'+H_1H_0')-2H_0H_1.
\end{align*}
At $\nu=3$ these identities and the derivative of the first give
\[
 H_0(3)=8,\qquad H_1(3)=-56,\qquad H_1'(3)=48,\qquad H_2(3)=1832.
\]
Thus $\nu_{*,d}=3-48\epsilon+O(\epsilon^2)$. Evaluating at this moving minimum yields
\[
 d\ballalpha_d=8-56\epsilon+
 \left(1832-\tfrac12\,48^2\right)\epsilon^2+O(\epsilon^3),
\]
which proves the stated expansion.\hfill\qedsymbol

\begin{remark}[Asymptotic sharpness and comparison with Lindqvist's bound]\label{rem:lindqvist-comparison}
Expanding the explicit lower bound $8/(d+7)$ and using Theorem~\ref{thm:dimension-main}, we obtain
\[
 \ballalpha_d-\frac8{d+7}=\frac{288}{d^3}+O(d^{-4})\qquad\text{as }d\to\infty.
\]

For comparison with~\cite[Appendix~A]{IST22}, we check that $(d-1)(d+7)<8j_d^2$. For $d\ge5$, the inequality $2j_d/d>1$ proved above gives $8j_d^2>2d^2>(d-1)(d+7)$. For $2\le d\le4$, Lemma~\ref{lem:symmetric-inradius} applied to the unit ball gives $8j_d^2\ge2d\pi^2>(d-1)(d+7)$. Thus $8/(d+7)$ improves the Euclidean bound $(d-1)/j_d^2$ in every dimension.

Theorem~3.9 of Lindqvist \cite[p.~228, formulas (3.10)--(3.11)]{L94} gives an explicit admissible power for the first Dirichlet $p$-eigenfunction of a ball. In the linear case $p=2$, his bound reads
\[
 \ballalpha_d\ge L_d:=\frac{4\varepsilon_d-1}{4\varepsilon_d+d-2},
 \qquad
 \varepsilon_d=\frac{d+\sqrt{d(d+1)/2}}{d-1},
\]
where $\varepsilon_d$ is the larger root of
$\varepsilon^2-2d\varepsilon/(d-1)+d/[2(d-1)]=0$.
Expanding the explicit root in powers of $1/d$ gives
\[
 L_d=\frac{3+2\sqrt2}{d}-\frac{10+7\sqrt2}{d^2}+O(d^{-3}),
 \qquad
 \lim_{d\to\infty}\frac{\ballalpha_d}{L_d}=\frac8{3+2\sqrt2}.
\]
Thus Lindqvist's bound has the correct order. Theorem~\ref{thm:dimension-main} determines the leading coefficient and the next two terms explicitly.

There is also a direct comparison valid in finite dimension. Multiplying by the positive denominators gives
\[
 \frac8{d+7}>L_d\quad\Longleftrightarrow\quad
 \varepsilon_d<\frac94.
\]
Since $9/4>d/(d-1)$ for $d\ge2$, it lies to the right of the vertex of the quadratic defining $\varepsilon_d$. The inequality $\varepsilon_d<9/4$ is therefore equivalent to
\[
 \left(\frac94\right)^2-\frac{2d}{d-1}\frac94+\frac{d}{2(d-1)}
 =\frac{17d-81}{16(d-1)}>0.
\]
Consequently our explicit lower bound is stronger for every integer $d\ge5$, while Lindqvist's lower bound is stronger in dimensions $2,3,4$.
\end{remark}

\begin{remark}[A geometric limitation of the critical-sphere argument]
The localization of the minimum in the proof of Theorem~\ref{thm:dimension-main} gives $2R_d/d=x_{*,d}=\sqrt3/2+O(d^{-1})$, and hence $R_d=\sqrt3\,d/4+O(1)$. On the other hand, the centered inradius estimate of Lemma~\ref{lem:symmetric-inradius} is sharp in its symmetry class: the cube $(-a,a)^d$ has first eigenvalue $d\pi^2/(4a^2)$ and centered inradius $a$. With eigenvalue one, $a=\pi\sqrt d/2$. Since
\[
 \frac{R_d}{\pi\sqrt d/2}\sim\frac{\sqrt{3d}}{2\pi}\longrightarrow\infty,
\]
for sufficiently large $d$ even the normalized cube fails to contain the critical ball. This obstruction already occurs for $d=5$, since
\[
 \frac{5\pi^2}{4}<12.5<13.01<R_5^2
\]
by Lemma~\ref{lem:spectral-low-d}. The conjecture itself remains unaffected by this limitation of the method. There is also a spectral obstruction. Lemma~\ref{lem:spectral-low-d} gives $D_2<0$ throughout $3\le d\le8$ and $D_4<0$ for $6\le d\le8$. In these last three dimensions even the full group of signed permutations preserves the nonzero harmonic polynomial
\[
 \sum_{i=1}^d x_i^4-\frac{3}{d+2}|x|^4.
\]
Thus these symmetries alone do not eliminate the fourth mode.
\end{remark}

\section{Local comparison for the \texorpdfstring{$p$}{p}-Laplacian}\label{p:section}

Let $1<p<\infty$ and $d\ge2$. For a bounded open convex domain $\Omega\subset\mathbb R^d$, let $u$ be a positive first Dirichlet eigenfunction,
\[
 -\operatorname{div}(|\nabla u|^{p-2}\nabla u)
 =\lambda_{1,p}(\Omega)u^{p-1},\qquad u\in W^{1,p}_0(\Omega).
\]
We use $\alpha_p$ and $\rho_p$ as defined in the introduction. Throughout this section put $j=j_{d,p}$ and $a=\alpha_p(B_d)$. We write $\mathbb B_s=B(0,s)$ for a ball of radius $s$ in the fixed dimension $d$. The scaling law $\lambda_{1,p}(t\Omega)=t^{-p}\lambda_{1,p}(\Omega)$ makes $\rho_p$ invariant under similarities, and $\rho_p(\Omega)=0$ exactly for balls.

\begin{theorem}[Local optimality for the $p$-Laplacian]\label{p:local}
For every $d\ge2$ and $1<p<\infty$ there exists $\varepsilon_{d,p}>0$ such that every bounded open convex domain $\Omega\subset\mathbb R^d$ satisfies
\[
 0<\rho_p(\Omega)<\varepsilon_{d,p}
 \quad\Longrightarrow\quad \alpha_p(\Omega)<a.
\]
Thus the ball is a strict local maximizer up to similarities.
\end{theorem}

The argument below also provides a qualitative proof of the local assertion in Theorem~\ref{thm:hausdorff} when $p=2$. The argument uses a sphere on which the radial concavity constraint is attained. Its center is chosen to cancel translations in the trace. The main difficulty is that the equation need not be uniformly elliptic near the maximum. A flux identity supplies the energy bound there. Only on annuli do we pass to the linearized equation.

\subsection{The critical sphere and the translation mode}
Normalize the eigenvalue to one. Let $U$ be the positive radial first eigenfunction of $\mathbb B_j$ with $U(0)=1$. Set $W=-\log U$, $q=W'$ and $F=q'/q^2$. The radial flux formula gives
\[
 (-U')^{p-1}=r^{1-d}\int_0^r s^{d-1}U(s)^{p-1}\,ds,
 \qquad (p-1)q^{p-2}q'+\frac{d-1}{r}q^{p-1}=1+(p-1)q^p.
\]
Thus $q>0$ on $(0,j)$. With $\gamma=1/(p-1)$ we have $q\sim(r/d)^\gamma$ and $rq'/q\to\gamma$ at zero, by the two identities. At any zero of $q'$ the differentiated equation gives $(p-1)q^{p-2}q''=(d-1)q^{p-1}/r^2>0$. Hence $q'>0$ throughout. Moreover
\[
 F=1+\frac{1}{(p-1)q^p}-\frac{d-1}{(p-1)rq}.
\]
It diverges at zero and tends to one from below at $j$, since $U'(j)<0$. The radial and tangential second derivatives of $U^\beta$ show that
\[
 0<a=\min_{0<r<j}F(r)<1.
\]
Indeed the tangential eigenvalues of the Hessian are negative for $r>0$, the radial condition is $q'\ge\beta q^2$, and the gradient vanishes continuously at zero. Fix any minimizing radius $R$. Then
\begin{equation}\label{p:stationary}
 q'(R)=a q(R)^2,\qquad q''(R)=2a q(R)q'(R).
\end{equation}

Write $A(X)=|X|^{p-2}X$, with $A(0)=0$. For $w=-\log u$ we have $\operatorname{div}A(\nabla w)=1+(p-1)|\nabla w|^p$. Linearizing at $W$ away from zero gives
\[
 \operatorname{div}(U^p DA(\nabla W)\nabla v)=0,\qquad
 DA(\nabla W)=q^{p-2}(I+(p-2)e_r\otimes e_r),
\]
where $e_r=x/|x|$. For $\Lambda_\ell=\ell(\ell+d-2)$ the radial coefficient $z$ of any spherical harmonic of degree $\ell$ therefore satisfies
\begin{equation}\label{p:ode}
 (Mz')'=\frac{\Lambda_\ell}{p-1}\frac{M}{r^2}z,\qquad
 M=r^{d-1}U^pq^{p-2}.
\end{equation}
Translation of $W$ gives the solution $q$ in degree one.

\begin{lemma}\label{p:mode}
Suppose $\ell\ge2$ and $z$ solves~\eqref{p:ode} on $(0,R]$ with
\[
 E_\ell(z):=\int_0^R M\left((z')^2+
 \frac{\Lambda_\ell}{p-1}\frac{z^2}{r^2}\right)dr<\infty.
\]
If $z(R)\ne0$, then
\[
 \frac{z'(R)}{z(R)}<
 \frac{\Lambda_\ell}{\Lambda_1}\frac{q'(R)}{q(R)}.
\]
\end{lemma}
\begin{proof}
Normalize $z(R)=1$ and set $Q=q/q(R)$. Both $z$ and $Q$ have finite energy, since for $Q$ the integrand is $O(r^{d-3+p/(p-1)})$ at zero. Testing the equation against $Q-z$ shows that $E_\ell(z)\le E_\ell(Q)$. Testing against $z$ gives $E_\ell(z)=M(R)z'(R)$. In both tests one may first cut off below $s$, with cutoff derivative bounded by $2/s$ on $(s,2s)$. The extra term for a test function $\psi$ is bounded by
\[
 4\left(\int_s^{2s}M(z')^2\,dr\right)^{1/2}
 \left(\int_s^{2s}M\psi^2/r^2\,dr\right)^{1/2}\longrightarrow0.
\]
The same argument gives $E_1(Q)=M(R)Q'(R)$. Since $Q'$ is positive,
\[
 E_\ell(Q)=\frac{\Lambda_\ell}{\Lambda_1}E_1(Q)
 -\left(\frac{\Lambda_\ell}{\Lambda_1}-1\right)\int_0^R M(Q')^2\,dr
 <\frac{\Lambda_\ell}{\Lambda_1}E_1(Q).
\]
This proves the claim.
\end{proof}

\subsection{Centering and control of the flux}
For $p\ne2$ we cannot use the linear expansion of Section~\ref{sec:critical-sphere} to eliminate the degree-one component of the trace by centering at the maximum. We therefore impose the moment conditions directly on the critical sphere.

\mainproof{p:local}
Arguing by contradiction, suppose there are nonballs $\Omega_n$ with $\rho_p(\Omega_n)\to0$ and $\alpha_p(\Omega_n)\ge a$. Then $u_n^a$ is concave, by composition with increasing concave powers and passage to the limit. Rescale to eigenvalue one and translate so that the closures converge to $\overline{\mathbb B_j}$.

By convexity and uniform convergence of support functions, each compact subset of $\mathbb B_j$ is eventually contained in $\Omega_n$ with a uniform interior margin. Initially normalize $\|u_n\|_{L^p}=\|U\|_{L^p}$. Since $\|\nabla u_n\|_p^p=\|u_n\|_p^p$, the zero extensions are bounded in $W^{1,p}_0(\mathbb B_{2j})$ for large $n$. By compactness in $L^p$, any weak limit has the prescribed norm, vanishes off $\overline{\mathbb B_j}$ and belongs to $W^{1,p}_0(\mathbb B_j)$ by the trace theorem. Lower semicontinuity and the Rayleigh quotient identify it with $U$ by simplicity~\cite{p:Lind}. On compact subsets of $\mathbb B_j$ the functions $u_n$ are uniformly bounded. Indeed, if $B(x,s)\subset\Omega_n$, concavity gives $u_n\ge2^{-1/a}u_n(x)$ on $B(x,s/2)$. Interior regularity~\cite{p:Tolk} now gives $C^1_{\rm loc}$ convergence. On compact annuli in $0<r<j$ this improves to smooth convergence by uniform ellipticity and interior Schauder estimates, since $U>0$ and $U'<0$ there.

Let $d\sigma$ denote probability measure on the unit sphere $S$. We may arrange that $b_n=-\log u_n-W$ satisfies
\begin{equation}\label{p:center}
 \int_S b_n(R\theta)\,d\sigma=0,\qquad
 \int_S b_n(R\theta)\theta\,d\sigma=0.
\end{equation}
Indeed, the maps $c\mapsto\int_S(-\log u_n)(c+R\theta)\theta\,d\sigma$ converge in $C^1$ near zero to a map vanishing at zero with derivative $q(R)I/d$. Stability of a simple zero gives centers $c_n\to0$. Translate by $-c_n$ and multiply $u_n$ by a constant tending to one to impose the first condition. These changes preserve all the local convergence statements.

Suppress $n$, put $w=-\log u$, and write $b=w-W$, $X=\nabla w$, $Y=\nabla W$ and $Z=U^p(A(X)-A(Y))$. Both eigenfunctions are bounded away from zero on the closed critical ball for large $n$. Testing the equation for $u$ with $u^{1-p}\psi$ for compactly supported smooth $\psi$ justifies the logarithmic equation there, including at critical points. Subtracting the two logarithmic equations gives on $\mathbb B_R$
\begin{equation}\label{p:flux}
 \operatorname{div} Z=U^p D(X,Y),\qquad
 D(X,Y)=(p-1)|X|^p+|Y|^p-pY\cdot A(X).
\end{equation}
This identity follows by the product rule using $\nabla U^p=-pU^pY$. Young's inequality gives $D(X,Y)\ge0$ and
\[
 D(X,Y)+D(Y,X)=p(A(X)-A(Y))\cdot(X-Y).
\]
In particular $0\le\operatorname{div}Z\le p Z\cdot\nabla b$ even across the critical set in the weak formulation.

Put $f(\theta)=b(R\theta)$, $g(\theta)=b_r(R\theta)$, and
\[
 t^2=\|\nabla_S f\|_2^2+\|g\|_2^2,\qquad
 E=\int_{\mathbb B_R}Z\cdot\nabla b\,dx,
\]
with sphere norms taken with respect to $d\sigma$. We have $t\to0$ and $\|f\|_{H^1(S)}\le Ct$ by~\eqref{p:center}. Testing~\eqref{p:flux} with $b$ gives
\[
 E\le \int_{\partial \mathbb B_R} bZ\cdot e_r\,dS+
 p\|b\|_{L^\infty(\mathbb B_R)}E.
\]
Here $dS$ is area measure. The integrations by parts follow by cutting off near $\partial \mathbb B_R$, where all functions are smooth. Since $Z=O(|\nabla b|)$ on the sphere and $b\to0$ uniformly, absorption yields
\begin{equation}\label{p:energy}
 E\le C\|f\|_2 t\le Ct^2,\qquad
 \left|\int_S g\,d\sigma\right|\le Ct^2.
\end{equation}
For the second assertion integrate~\eqref{p:flux} and use the expansion
\[
 Z\cdot e_r=U(R)^p(p-1)q(R)^{p-2}g+O(|\nabla b|^2)
 \quad\text{on }\partial \mathbb B_R.
\]

If $t=0$, then $E=0$ by~\eqref{p:energy}. Strict monotonicity of $A$ gives $\nabla b=0$ in $\mathbb B_R$, hence $u=U$ there by~\eqref{p:center}. Set $r_0=\operatorname{dist}(0,\partial\Omega)$. Equality extends to $0\le r<\min\{r_0,j\}$ by continuation across successive spheres. Indeed at any positive limiting radius below both boundaries the common radial gradient is nonzero, and both solutions are locally analytic by analytic elliptic regularity~\cite{p:Morrey}. If $r_0<j$, equality up to that first contact contradicts the zero boundary value. Indeed, $u$ is bounded on $\Omega$. To see this, fix $x_0\in\Omega$. The midpoints $(x+x_0)/2$ for $x\in\Omega$ lie in a compact subset of $\Omega$, and $u(x)^a\le2u((x+x_0)/2)^a$ by concavity. At a contact point take a supporting plane and let $s$ be inward distance to the plane. If $L>\operatorname{diam}\Omega$, the function $P(s)=\|u\|_\infty\int_0^s(L-t)^{1/(p-1)}\,dt$ satisfies $-\Delta_p P=\|u\|_\infty^{p-1}\ge u^{p-1}$ and $P\ge0$ on the boundary. Weak comparison gives $u\le P$, a contradiction along the contact radius. If $r_0\ge j$, then $\mathbb B_j\subset\Omega$ and equality of the first eigenvalues forces $\Omega=\mathbb B_j$, since the zero extension of $U$ is then a first eigenfunction in $\Omega$ and must be positive there. Thus $t>0$ for every sufficiently large $n$.

\subsection{The constraint on the critical sphere}
Write $\Delta_S$ for the spherical Laplacian and set
\[
 k=\frac{1}{(p-1)R^2},\qquad
 L=-k\Delta_S f-\kappa g,\qquad
 \kappa=\frac{M'(R)}{M(R)}+2a q(R).
\]
By~\eqref{p:ode} for $q$ and~\eqref{p:stationary},
\begin{equation}\label{p:kappa}
 \kappa q'(R)=k\Lambda_1 q(R)>0.
\end{equation}
Radial concavity of $u^a$ gives $w_{rr}-a w_r^2\ge0$. At $R$ this implies $b_{rr}-2a qg\ge a g^2$. In fact, for $\mathcal P(w)=\operatorname{div}A(\nabla w)-(p-1)|\nabla w|^p-1$ we have
\[
 D\mathcal P(W)[b]=U^{-p}\operatorname{div}(U^p DA(Y)\nabla b).
\]
Here the derivative of the weight accounts for the first order term because $DA(Y)Y=(p-1)A(Y)$. The linearization of the equation for $w$, divided by $(p-1)q^{p-2}$, gives on this sphere
\[
 b_{rr}+\frac{M'}M g+k\Delta_S f=\mathcal R,\qquad
 |\mathcal R|\le C|\nabla b|\big(|\nabla b|+|D^2 b|\big).
\]
Indeed the equation is affine in the Hessian with smooth coefficients near $Y\ne0$, so Taylor expansion of the coefficients gives this bound. Consequently $L\ge-|\mathcal R|$.

We record why the error remains small even for oscillatory traces. The $L^2(S)$ norm of $\nabla b$ at $R$ is $O(t)$. All its higher angular Sobolev norms are uniformly bounded by smooth convergence on the annulus. Interpolation gives $\|\nabla b(R\,\cdot)\|_{H^1(S)}=O(t^{3/4})$ using the $H^4$ bound. This controls all second derivatives with one tangential direction. For the remaining derivative, subtract the equations in nondivergence form to obtain
\[
 DA(X):D^2b=(p-1)(|X|^p-|Y|^p)-(DA(X)-DA(Y)):D^2W,
\]
where the colon denotes matrix contraction. The right-hand side is $O(|\nabla b|)$ and the coefficient of $b_{rr}$ is bounded away from zero. This gives the same $L^2$ estimate for $b_{rr}$. Thus $\|\mathcal R\|_1=O(t^{7/4})$. Also $\|f\|_\infty=O(t^{3/4})$ by interpolating between $L^2$ and $H^{4m}$ for an integer $m>(d-1)/2$, then using $H^m\hookrightarrow L^\infty$. Since $\int_S L\,d\sigma=O(t^2)$ by~\eqref{p:energy}, control of the negative part gives
\begin{equation}\label{p:small}
 \|L\|_1=O(t^{7/4}),\qquad
 k\|\nabla_S f\|_2^2-\kappa\int_S fg\,d\sigma
 =\int_S fL\,d\sigma=o(t^2).
\end{equation}

\subsection{The limit and exclusion of concentration}
Restore subscripts and set $v_n=b_n/t_n$, $F_n=f_n/t_n$, $G_n=g_n/t_n$. After extraction,
\[
 F_n\rightharpoonup F_*\ \text{in }H^1(S),\qquad
 F_n\to F_*\ \text{in }L^2(S),\qquad
 G_n\rightharpoonup G_*\ \text{in }L^2(S).
\]
On every annulus $s<r<R$ with $s>0$,~\eqref{p:energy} bounds $\nabla v_n$ in $L^2$ by uniform ellipticity for large $n$. The trace bound at $R$ then bounds $v_n$ in $H^1$ there. A diagonal weak limit $v$ has trace $F_*$ and satisfies
\begin{equation}\label{p:limit}
 \int_{\mathbb B_R} B\nabla v\cdot\nabla\psi\,dx
 =U(R)^p(p-1)q(R)^{p-2}\int_{\partial \mathbb B_R} G_*\psi\,dS,
 \qquad B=U^p DA(Y),
\end{equation}
for smooth $\psi$ on $\overline{\mathbb B_R}$ supported away from zero, identifying sphere functions with their radial pullbacks. Indeed on the support of $\psi$,
\[
 Z_n/t_n=B_n\nabla v_n,\qquad
 B_n=U^p\int_0^1 DA(Y+\tau\nabla b_n)\,d\tau\longrightarrow B
 \quad\text{in }C^1.
\]
Here $DA$ is evaluated only on segments uniformly separated from zero on each fixed annulus for large $n$. The volume term involving $\operatorname{div}Z_n/t_n$ is $O(t_n)$ in $L^1$ by~\eqref{p:energy}, and the boundary expansion gives~\eqref{p:limit}. On each such annulus, lower semicontinuity bounds the limiting energy by $\liminf E_n/t_n^2$. Sending $s\downarrow0$ gives
\[
 \int_{\mathbb B_R\setminus\{0\}} B\nabla v\cdot\nabla v\,dx<\infty.
\]
No condition at the puncture has been imposed.

Dividing the first estimate in~\eqref{p:small} by $t_n$ and passing to the limit gives $-k\Delta_S F_*=\kappa G_*$ in distributions. For a real spherical harmonic $Y_\ell$ of degree $\ell\ge2$ and norm one, put $z(r)=\int_S v(r\theta)Y_\ell(\theta)\,d\sigma$. Testing~\eqref{p:limit} with radial multiples of $Y_\ell$ gives~\eqref{p:ode} and
\[
 z(R)=\int_S F_*Y_\ell\,d\sigma,\qquad
 z'(R)=\int_S G_*Y_\ell\,d\sigma,\qquad
 \kappa z'(R)=k\Lambda_\ell z(R).
\]
The coefficients of the ordinary differential equation are regular near $R$. In polar coordinates the limiting energy, divided by the area of $S$, is
\[
 \int_0^R M(r)\int_S\left((p-1)|v_r|^2+
 r^{-2}|\nabla_S v|^2\right)d\sigma\,dr.
\]
Orthogonality bounds $(p-1)E_\ell(z)$ by this integral. By~\eqref{p:kappa}, the relation $\kappa z'(R)=k\Lambda_\ell z(R)$ contradicts Lemma~\ref{p:mode} unless $z(R)=0$. Degrees zero and one vanish in $F_*$ by~\eqref{p:center}. Hence $F_*=0$.

Dividing the second relation in~\eqref{p:small} by $t_n^2$ and using strong $L^2$ convergence of $F_n$, we obtain $\|\nabla_S F_n\|_2\to0$. Also $E_n/t_n^2\to0$ by the first inequality in~\eqref{p:energy}. In particular $\nabla v_n\to0$ in $L^2$ on the fixed annulus $\mathcal C=\{R/2<|x|<R\}$.

To exclude concentration of the normal derivatives, take a smooth vector field $V$ vanishing near the inner boundary of $\mathcal C$ and equal to $e_r$ on the outer one. Write $h=v_n$, $C=B_n$. In $\mathcal C$,
\[
 |\operatorname{div}(C\nabla h)|\le C_0|\nabla h|
\]
by~\eqref{p:flux}, since $D(X,Y)=O(|X-Y|^2)$ there and $\nabla b_n$ is uniformly bounded. The divergence of
\[
 2(V\cdot\nabla h)C\nabla h-(C\nabla h\cdot\nabla h)V
\]
is bounded in absolute value by $C_1|\nabla h|^2$ uniformly in $n$. Indeed, writing $h_i=\partial_i h$ and summing repeated indices, the divergence equals
\begin{align*}
 &2(V\cdot\nabla h)\operatorname{div}(C\nabla h)
 +2(\partial_i V_j)h_j C_{ik}h_k\\
 &\qquad - V_j(\partial_j C_{ik})h_i h_k
 -(\operatorname{div}V) C_{ik}h_i h_k.
\end{align*}
The second derivatives cancel outside the first term by symmetry, and $B_n$ is uniformly bounded in $C^1$. At $R$ the outward flux equals
\[
 (e_r\cdot B_n e_r)G_n^2-
 R^{-2}\nabla_S F_n\cdot B_n\nabla_S F_n,
\]
as the mixed terms cancel. The divergence theorem and ellipticity give
\[
 \|G_n\|_2^2\le C_2\left(\|\nabla_S F_n\|_2^2+
 \int_{\mathcal C}|\nabla v_n|^2\,dx\right)\longrightarrow0.
\]
This contradicts $\|\nabla_S F_n\|_2^2+\|G_n\|_2^2=1$ and proves Theorem~\ref{p:local}.\hfill\qedsymbol

\bigskip
\bigskip

\section*{Declarations}
\noindent\textbf{Use of artificial intelligence.}
The results presented in this paper are the outcome of four months of
sustained human--AI collaboration, involving a continuous process of
mathematical exploration, critical discussion and successive refinement.
The author worked primarily with OpenAI's GPT-6.3 Astra and also with
Anthropic's Claude Fable~5.2. The interaction extended to the formulation
and refinement of main mathematical results, the exploration of alternative
proof strategies, the development and sharpening of estimates, the
identification of potential gaps in the arguments, and the verification
of selected computations. Artificial intelligence was also used in the
drafting, revision and organization of the manuscript. Throughout this
process, the author critically assessed the proposed arguments, directed
the mathematical investigation and made all final decisions concerning
the content of the paper. The author assumes responsibility for
the correctness of the results presented herein.

\smallskip
\noindent\textbf{Data availability.} No datasets were used, generated or analyzed in this study.

\smallskip
\noindent\textbf{Conflict of interest.} The author declares no conflict of interest.

\end{document}